\documentclass{article}
\usepackage[a4paper, total={16cm, 23cm}]{geometry}

\usepackage[numbers,sort&compress]{natbib}

\usepackage{amsmath}
\usepackage{amssymb}
\usepackage{mathtools}
\usepackage{graphicx}
\usepackage[colorlinks=true, allcolors=blue]{hyperref}

\usepackage{algorithm}
\usepackage{algpseudocode}

\usepackage{caption}
\usepackage{subcaption}

\usepackage{xspace}

\usepackage{tikz}
\usetikzlibrary{shapes.geometric}    
\usepackage{pgfplots}
\pgfplotsset{compat=1.16}
\usepgfplotslibrary{groupplots}      
\usetikzlibrary{external}

\newcommand{\primotest}{f_{\text{czer}}\xspace}
\newcommand{\secondotest}{f_{\text{disc}}\xspace}
\newcommand{\sestotest}{f_{\text{cinf}}\xspace}
\newcommand{\nonotest}{f_{\text{cusp}}\xspace}
\newcommand{\decimotest}{f_{\text{cone}}\xspace}

\pgfplotscreateplotcyclelist{ResultsCycleList}
{
    thick,solid,col3,every mark/.append style={fill=col3},mark=square*,mark options={solid}\\
	thick,solid,col4,every mark/.append style={fill=col4},mark=diamond*,mark options={solid}\\
    thick,solid,col1,every mark/.append style={fill=col1},mark=*,mark options={solid}\\
    thick,dashed,col3,every mark/.append style={fill=col3},mark=square*,mark options={solid}\\
	thick,dashed,col4,every mark/.append style={fill=col4},mark=diamond*,mark options={solid}\\
    thick,dashed,col1,every mark/.append style={fill=col1},mark=*,mark options={solid}\\
}

\newcommand{\dom}{\boldsymbol{\Omega}\xspace}
\renewcommand{\H}{\mathcal{H}^{\dom}\xspace}
\newcommand{\Sr}{\mathcal{S}_{\mathcal{I}_{w_0,\tau_0}}^{\boldsymbol{\Omega}}\xspace}
\newcommand{\Ur}{\mathcal{U}_{\mathcal{I}_{w_0,\tau_0}}^{\boldsymbol{\Omega}}\xspace}
\newcommand{\M}{\Xi\xspace}
\newcommand{\HM}{\M^{\dom}}
\newcommand{\Ukunif}{\mathcal{U}_{\mathcal{I}_{w_0,\tau_0,k}}\xspace}
\newcommand{\Skunif}{\mathcal{S}_{\mathcal{I}_{w_0,\tau_0,k}}\xspace}

\newcommand{\Iset}{\mathcal{I}_{w}\xspace}
\newcommand{\ii}{\boldsymbol{i}}
\newcommand{\xx}{\boldsymbol{x}}

\newcommand{\proposed}{HB-ASG\xspace}
\newcommand{\uniform}{TB-GSG\xspace}
\newcommand{\full}{HB-ATG\xspace}

\newcommand{\eg}{e.g.,\xspace}
\newcommand{\ie}{i.e.,\xspace}

\definecolor{mygray}{gray}{0.7}

\definecolor{col0}{RGB}{187,187,187} 
\definecolor{col1}{RGB}{0,119,187} 
\definecolor{col2}{RGB}{0,153,136} 
\definecolor{col3}{RGB}{238,119,51} 
\definecolor{col4}{RGB}{204,51,17} 
\definecolor{col5}{RGB}{238,51,119} 
\definecolor{col6}{RGB}{129,188,206} 
\definecolor{col7}{RGB}{140,169,207} 
\definecolor{col8}{RGB}{123,123,169} 

\begin{document}
\let\WriteBookmarks\relax
\def\floatpagepagefraction{1}
\def\textpagefraction{.001}

\title{Spatially adaptive sparse-grid approximation via a combination technique of HB-spline least-squares}  

\author{Cesare Bracco$^1$, Carlotta Giannelli$^1$, Sofia Imperatore$^{2,3}$,\\
Ernesto Palchetti$^1$, Lorenzo Tamellini$^2$
  }

\date{
\today\\[1ex]
\small
$^1${
    Dipartimento di Matematica e Informatica ``U. Dini'', Università degli Studi di Firenze, Florence, Italy
  (\texttt{cesare.bracco@unifi.it}, \texttt{carlotta.giannelli@unifi.it}, \texttt{\texttt{ernesto.palchetti@unifi.it}}).}
\\[1ex]
  $^3${
    Istituto di Matematica Applicata e Tecnologie Informatiche ``E. Magenes'', Consiglio Nazionale delle Ricerche,
      Pavia, Italy 
  (\texttt{lorenzo.tamellini@imati.cnr.it}).}
\\[1ex]
$^2${Institute for Complex Molecular Systems, Department of Biomedical Engineering, Eindhoven University of Technology, Eindhoven, The Netherlands
  (\texttt{s.imperatore@tue.nl}).}
}

\maketitle

\begin{abstract}
We consider the design and analysis of function approximation methods with splines on sparse grids. 
In particular, we introduce a combination technique of least-squares approximations based on spatially adaptive grids with locally refined spline spaces.  
Leveraging state-of-the-art adaptive spline constructions, we consider hierarchical B-splines to locally refine computational meshes and (sparse) grids at the same time. A selection of numerical results validates the proposed approach.
\end{abstract}

\paragraph{Keywords} Sparse grids;\ Combination technique;\ Spatial adaptivity;\ Local refinement;\ Hierarchical B-splines;\ High dimensional approximation

\section{Introduction}
The efficient approximation of high-dimensional functions is a central task in many applications of science and engineering.
This paper focuses on improving two aspects of this computational framework:
the discretization process, via efficient techniques that concentrate samples
in the proximity of the main features of the function to be approximated
(\emph{spatial adaptivity}),
and the approximation stage, using suitable function spaces.
Our main ingredients are \emph{splines} and \emph{sparse grids}.

Splines are piecewise polynomial functions satisfying prescribed smoothness conditions at the interfaces between polynomial pieces.
They are widely used in a broad range of applications because of their regularity,
locality, as well as of the the geometric and numerical properties of the B-spline basis;
see, \eg \cite{deboor2001,farin_curves_2006,piegl_1997}.
The simplicity of the tensor-product construction of multivariate B-splines, however, 
has two drawbacks: it prevents strictly localized refinement and
it runs into the \emph{curse of dimensionality} \cite{bellman_1961}
(\ie the exponential increase of degrees of freedom with respect to the number of dimensions).
The former limitation has been widely addressed in the past years, and can be overcome by
 multilevel spline constructions, such as hierarchical B-splines (HB-splines) \cite{kraft_1997}
and truncated hierarchical B-splines (THB-splines) \cite{giannelli_2012,giannelli_2014}.
More flexible adaptive spline models include, for instance, LR-splines \cite{dokken_2013,bracco_2025} and PB-splines \cite{engleitner_2017}. While these approaches offer greater flexibility in refinement strategies, their less structured (non-hierarchical) nature prevents them from directly exploiting the advantages of multilevel tensor-product representations.

Limiting the impact of the curse of dimensionality is instead a less-discussed issue in the splines literature.
A possible avenue to tackle this issue is to resort to so-called \emph{sparse-grid}
constructions. Sparse grids were introduced in \cite{smolyak63} and are 
a well-established and flexible tool to limit the impact of the curse of dimensionality 
in several fields: from function approximation and quadrature to solving high-dimensional PDEs,
data classification, Monte Carlo path simulations etc; see \eg \cite{bungartz_2004,wolfers.tempone:smolyak}.
In the context of sparse-grid function approximation, a few alternative approaches have been proposed
to tackle spatial
adaptivity: purely spatially adaptive/feature-chasing schemes 
\cite{ma.zabaras:locally.adapt,pfluger_2010_arcticle,jakeman.archi.xiu:discont} 
changes of variables \cite{webster:discontinuities},
piecewise approximations on hyperrectangular partitions \cite{foo.wan.karniadakis:multi-coll,galetzka.loukrezis.roemer.eal:hp-adapt-ME-coll},
Voronoi cells \cite{Rushdi.eal:voronoi}, and simplices from Delaunay triangulations \cite{witteveen.iaccarino:simplexENO,Fuchs.garcke:simplex}.

A handful of works in literature have explored the combination of sparse grids and splines:
rates of convergence for splines interpolants and quasi-interpolants on sparse grids have been derived in \cite{sickel_2011,ying_2011,dung_2012},
while a solver for PDEs combining splines technology (more precisely, the isogeometric approach)
and sparse grids is discussed in \cite{beck.eal:sparse-IGA,beck.eal:MISC-IGA}.
However, these contributions did not focus on \emph{spatial adaptivity} of the spline space, which requires a substantial 
increase in conceptual and algorithmic complexity. 
Major contributions in this sense are presented in
\cite{valentin_2022,rehme_2021,valentin_pfluger_opt_2016,valentin_rohrle_bio_2018,rehme:HBsplines-proceedings_2,rehme:HBsplines-proceedings_1},
which investigate spline-based sparse-grid function approximation with spatial adaptivity
building on the seminal work \cite{pfluger_2010_arcticle} that was instead using piecewise-linear basis functions.

In particular, the authors of \cite{valentin_2022,rehme_2021,valentin_pfluger_opt_2016,valentin_rohrle_bio_2018,rehme:HBsplines-proceedings_2,rehme:HBsplines-proceedings_1}
follow the approach of \cite{pfluger_2010_arcticle} in that they employ the so-called \emph{hierarchical construction} of sparse grids,
which requires introducing bases for the differences between consecutive spline spaces,
and thus needs dedicated spline constructions. 
In this paper, we are instead interested in the use within a sparse-grid framework of the above-mentioned \emph{(T)HB-splines},
which are well-established state-of-the-art splines for spatial adaptivity, see, e.g., \cite{bracco2017,bracco2019,bracco2023,giannelli2025}. 
This can be obtained by employing the alternative \emph{combination-technique construction} of sparse grids,
which circumvents the problem of coming up with a base for differences of spline spaces by expressing a sparse-grid approximation
as a linear combination of several anisotropic tensor-grid approximations
(the difference between the two constructions
is clarified
in Sec.~\ref{sec:preliminary-sparse-grids}).
More specifically, we borrow the construction proposed in \cite{obersteiner2021},
which introduces spatially adaptive sparse grids in combination technique for numerical quadrature:
we adjust such construction to our framework 
and finally propose 
a least-squares-based procedure that uses hierarchical B-splines within the combination-technique form of sparse grids
to approximate functions with local features and limited regularity.

Being grounded in the combination technique construction, our approach allows to exploit results and methods of (adaptive) splines already available, and furthermore has an edge on simplicity of implementation with
respect to the above-mentioned \cite{valentin_2022,rehme_2021,valentin_pfluger_opt_2016,valentin_rohrle_bio_2018,rehme:HBsplines-proceedings_2,rehme:HBsplines-proceedings_1}, as well as on parellelizability of the computations. 
On one hand, this lowers the bar for researchers in the sparse-grids community
to experiment with adaptive spline constructions, and in particular, with the hierarchical spline model here considered; on the other hand, this provides a means to researchers in the splines community
to break the curse of dimensionality and extend their work towards high-dimensional
domains.

The structure of this paper is as follows. Preliminary notions on tensor-product B-splines and their hierarchical extensions are presented in Sec.~\ref{sec:preliminaries},
together with the basics of approximation schemes based on a sparse-grid approach.
Sec.~\ref{sec:method} forms the core of the paper: it is devoted to spatially adaptive sparse grids in combination technique form and to the least-squares approximation of functions on such grids using hierarchical B-splines. The numerical examples are presented in Sec.~\ref{sec:numerical_eaxmples}. Finally, Sec.~\ref{sec:closure} concludes the paper.

\section{Preliminaries}\label{sec:preliminaries}
In this section, we provide background knowledge related to the development of the proposed method.
Therefore, we introduce both B-splines and their multivariate hierarchical extension, as well as sparse-grid approximations.

\subsection{B-splines}
B-splines have been widely adopted in many applications
due to their properties,
simplicity of construction, and approximation capability,
that enable the representation of complex shapes and the approximation of functions with high precision.

Let $\Omega=[a,b]\subset \mathbb{R}$ be a real interval, ${\boldsymbol{t}}=\{{t}_i\}_{i=0}^L$
a sequence of breakpoints
such that $a\equiv{t}_0<{t}_1<...<{t}_L\equiv b$, and $p\in \mathbb{N}$ a chosen (polynomial) degree. 
The spline space is defined as the space of piecewise polynomials on $\Omega$ of degree $p$, with maximum possible regularity at 
${\boldsymbol{t}}$. More precisely, denoting by $\Pi_p$ the space of polynomials of degree at most $p$,
\begin{equation*}
	S_{p,{\boldsymbol{t}}}\coloneqq\left\{ f:[a,b]\to \mathbb{R}\ \Big| f_{\big|{\left[{t}_i,{t}_{i+1}\right]}}\in \Pi_p, \ i=0,...,L-1 
    \,\wedge\,  \ \ f^{(j)}({t}_i^-)=f^{(j)}({t}_i^{+}), \ j< p, \ i>0 \right\},
\end{equation*} 
hence $S_{p,{\boldsymbol{t}}} \subset C^{p-1}([a,b])$.
The dimension of $S_{p, {\boldsymbol{t}}}$ corresponds to the dimension of the polynomial space of degree at most $p$
for each of the $L$ sub-intervals $[{t}_i,{t}_{i+1}]$, upon further imposing $p$ constraints
on every internal breakpoint ${t}_1,...,{t}_{L-1}$,	
which implies $d+1:=\text{dim}(S_{p, {\boldsymbol{t}}}) = p+L.$ 
Note that the number of degrees of freedom in the spline space is given not only by the degree $p$ of the polynomial pieces,
but also by the number of breakpoints, $L+1$, a quantity that is usually adapted for approximation tasks.

B-splines are a common choice as a basis for the spline space $S_{p,{\boldsymbol{t}}}$, 
see e.g., \cite{deboor_1993,farin_curves_2006,deboor2001}.
Let $\boldsymbol{\xi}$ be the so called extended knot vector associated to the breakpoints $\boldsymbol{{t}}$, defined as
\[
\boldsymbol{\xi} \coloneqq \left\{\xi_0,\ldots, \xi_{p-1}, \xi_{p}, \ldots, \xi_{d+1}, \xi_{d+2}, \ldots, \xi_{d+p+1}\right\},
\]
where $\left\{\xi_{p}, \ldots, \xi_{d+1}\right\} \equiv \left\{{t}_{0}, \ldots, {t}_{L}\right\}$, and $\left\{\xi_{0}, \ldots, \xi_{p-1}\right\}, \left\{\xi_{d+2}, \ldots, \xi_{d+p+1}\right\}$ are 
$p$ auxiliary knots at its beginning and at its end. Then, B-splines are defined recursively using the Cox-de Boor recurrence relation \cite{deboor_1972,cox_1972}, starting with B-spline of degree zero
\begin{equation*}
\label{eq:b_spline_grado0}
	B_{i,0}(x)=\begin{cases}
		1 & \text{if } x\in[\xi_i,\xi_{i+1}),\\
		0 & \text{otherwise},
	\end{cases}
\end{equation*}
for $i=0,\ldots,d+p$, with $B_{i,0}(x)$ identically zero if $\xi_i=\xi_{i+1}$.
Then, the B-spline of degree $1\le r\leq p$ can be defined as
\[
B_{i,r}(x) = \dfrac{x-\xi_i}{\xi_{i+r}-\xi_i} B_{i,r-1}(x) + 
\dfrac{\xi_{i+r+1}-x}{\xi_{i+r+1}-\xi_{i+1}}
B_{i+1,r-1}(x),
\]
for $i=0,\ldots, d+p-r$, where fractions with zero denominators are defined to be zero. Moreover, $B_{i,r}(x)$ is identically zero if $\xi_i=\xi_{i+r+1}$.
Note that the auxiliary knots
allow the definition of the basis functions with non-zero value on the boundary of the domain.
In this paper, the auxiliary knots are chosen as $p$ repetitions of the first and last breakpoints $a = t_0 \equiv \xi_{0} \equiv \ldots \equiv \xi_{p-1}$ and $b = t_{L} \equiv \xi_{d+2} \equiv \ldots \equiv \xi_{d+p+1}$, returning the so-called \emph{open knot vector}. 
The resulting knot vector $\boldsymbol{\xi}$ thus consists of $L+1+2p = d+p+2$ knots.

\begin{figure}[!tp]
\centering
    \begin{subfigure}[b]{0.3\textwidth}
    \centering
    \includegraphics{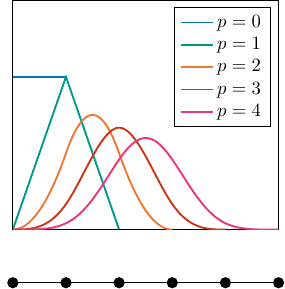}
    \end{subfigure}
    \hfill
    \begin{subfigure}[b]{0.3\textwidth}
        \centering
    \includegraphics{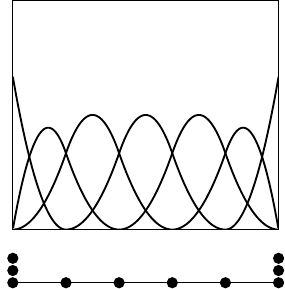}
    \end{subfigure}\hfill
    \begin{subfigure}[b]{0.3\textwidth}
        \centering
    \includegraphics{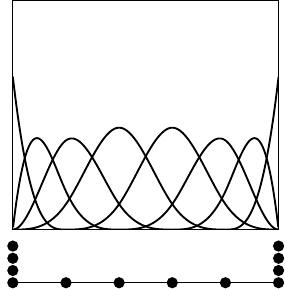}
    \end{subfigure}
    \caption{Left: B-splines of degrees 0 to 4. Center and right: B-splines of degree 2 and 3 defined over open knot vectors.}
\label{fig:basis} 
\end{figure}

Examples of B-splines of degree from 0 to 4 are shown in Fig.~\ref{fig:basis} on the left, while in the center and on the right,
we can see the whole basis for degrees 2 and 3 with uniform knot vector, and non-zero boundary basis functions.
Upon denoting the B-spline basis as the set $\mathcal{B}_p=\{B_{i,p}\}_{i=0}^{d}$ one has that
$S_{p, {\boldsymbol{t}}} = \text{span}(\mathcal{B}_p)$.

B-splines are widely used in the context of approximation and 3D modeling, because of 
properties such as local support, non-negativity, and partition of unity, 
which ensure local control and affine transformation invariance
for curves and surfaces obtained as a combination of B-splines.
The focus of this paper is the approximation of real functions, namely,
in the univariate case, given a function $f:[a,b]\subset \mathbb{R}\to \mathbb{R}$, approximate it
with a linear combination of univariate B-splines 
\begin{equation*}\label{eq:UniVariateSpline}
  f(x) \approx \mathcal{P}_d f(x) =\sum_{i=0}^d\lambda_i B_{i,p}(x), \quad x\in [a,b],
\end{equation*}
with $\lambda_i\in \mathbb{R}$ for $i=0,...,d$; 
these coefficients can be computed e.g. by least-squares \cite{giannelli2024:ls} (in this work we follow this approach),
upon knowing a set of $J$ samples $\{(x_j,f(x_j)\}_{j=1}^J$.

The univariate construction of B-splines can be easily generalized to the multivariate case through a tensor-product operation.
Let us denote by $[a_n,b_n]\subset \mathbb{R}$ the domain for the dimension $n=1,...,N$,
by $L_n+1$ the number of breakpoints ${\boldsymbol{t}}_{n}=\left({t}_{n,0},...,{t}_{n,L_n}\right)$ in the $n$-th  dimension,
and by $d_n+1$ the number of degrees of freedom of the spline space defined on $[a_n,b_n]$ as described before.
We define a partition of the N-dimensional domain $\Omega=[\boldsymbol{a},\boldsymbol{b}]=\bigotimes_{n=1}^N\left[a_n,b_n\right]
$, as the Cartesian product of the univariate partitions ${\boldsymbol{t}}_{n}$, $n=1,...,N$. 
We choose the same polynomial degree $p$ for the spline space of every dimension.
The extended knot vector $\boldsymbol{\xi}$ we defined in the univariate case is now replaced by a mesh $\M$. The (non-empty) quadrilateral elements $Q$
of $\M$ are the Cartesian product of $N$ open intervals between adjacent mesh values. 
Denoting with $\boldsymbol{i}=(i_1,...,i_N)\in \mathbb{N}^N$ a multi-index 
and with $B_{n,i_n,p}(x)$ the $i_n$-{th} element of the B-spline basis in the $n$-th dimension, we define the $N$-variate B-splines as 
\begin{equation*}
B_{\ii,p}\left(x_1,...,x_N\right)=\prod_{n=1}^NB_{n,i_n,p}\left(x_n\right), 
\quad \boldsymbol{i}\in \boldsymbol{D},
\end{equation*}
where $\boldsymbol{D}=\{0,...,d_1\}\times\{0,...,d_2\}\times ...\times \{0,...,d_N\}$. The multivariate tensor-product spline space is then $S_{p,\Xi}=\text{span}\left(\{B_{\ii},p \}_{\ii \in \boldsymbol{D}}\right)$.
The target function $f:[\boldsymbol{a},\boldsymbol{b}]\subset \mathbb{R}^N\to \mathbb{R}$ is approximated by a combination of $N$-dimensional B-splines:
\begin{equation}\label{eq:Ndim-splines}
  f(\xx) \approx \mathcal{P}_{\boldsymbol{D}}f(\xx)
  =\sum_{\boldsymbol{i}\in \boldsymbol{D}}\lambda_{\boldsymbol{i}}B_{\boldsymbol{i},p}(\xx),
  \quad \xx\in \Omega,
\end{equation}
where again $\lambda_{\boldsymbol{i}}\in \mathbb{R}$ $\forall \boldsymbol{i}\in \boldsymbol{D}$
are computed by least-squares, upon knowing a set of $J$ samples $\{(\xx_j,f(\xx_j)\}_{j=1}^J$, whose choice
is
detailed later on.

\subsection{Hierarchical B-splines}\label{sec:HBsplines}

The relatively easy implementation of the tensor-product construction has however some drawbacks. 
First, the tensor-product operation results in an exponential growth of the number of degrees of freedom of the spline space with respect to $N$, which limits our ability to tackle high-dimensional approximation problems. Moreover, by adding a knot to a single univariate knot vector $(\xi_{n,0},...,\xi_{n,d_n+p+1})$, the mesh $\M$ changes along all of the $N$ dimensions, denying the possibility for local refinements.
To allow this latter, we introduce a hierarchical construction of B-splines, the hierarchical B-splines (HB-splines), introduced in \cite{kraft_1997}, and further developed in \cite{giannelli_2012,giannelli_2014}. 

Let us consider a nested sequence of $\bar{l}>1$ $N$-variate B-spline spaces $S_{p,\M^0}\subset S_{p,\M^1}\subset \cdots \subset S_{p,\M^{\bar{l}-1}}$,
all defined on the domain $\Omega^0=\Omega$ and associated with a B-spline basis $\mathcal{B}_p^l$ and mesh $\M^l$
for $l=0,...,\bar{l}-1$. We now define a sequence of nested subdomains
$\Omega=\Omega^0\supseteq \Omega^1 \supseteq\cdots\supseteq\Omega^{\bar{l}-1}\supseteq\Omega^{\bar{l}}=\emptyset$,
where each subdomain $\Omega^l$ is the region we want to refine at the corresponding level $l$.
We assume that the boundary of every $\Omega^l$ coincides with the knot lines of ${\M}^{l-1}$,
and the domain $\Omega^l$ can be the union of more than one element of the mesh.
The hierarchical mesh $\HM$ and the hierarchical B-spline basis $\H$ are defined as
\begin{align}
\HM&:=\bigcup_{l=0,\ldots,\bar l-1} \left\{Q\in {\M}^l:\, Q\subseteq \Omega^l\land Q\not\subseteq \Omega^{l+1}\right\}, \label{eq:mesh-gerarchica}\\
{\H}&:=\bigcup_{l=0,\ldots,\bar l-1} \left\{B\in {\cal B}_p^l:\, \text{supp}(B) \subseteq \Omega^l\land \text{supp}(B)\not\subseteq \Omega^{l+1}\right\}, \nonumber
\end{align}
where $\dom=\{\Omega^l, l=0,...,\bar{l}\}$. 

\begin{figure}[!tp]
    \centering
    \begin{subfigure}[b]{0.3\linewidth}
    \centering
    \includegraphics{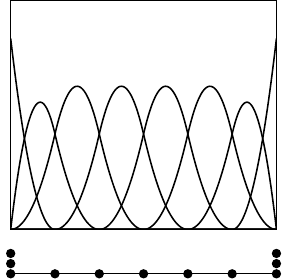}
    \end{subfigure}\hfill\begin{subfigure}[b]{0.3\linewidth}
    \centering
    \includegraphics{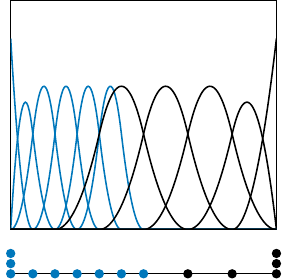}
    \end{subfigure}\hfill\begin{subfigure}[b]{0.3\linewidth}
    \centering
    \includegraphics{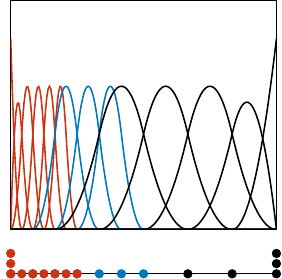}
    \end{subfigure}
    \caption{Left to right: Evolution of a univariate hierarchical bases $\H$ and meshes $\HM$ 
    when the maximum refinement level $\bar{l}-1$ increases
    as $\bar{l}=1,2,3$, with $\Omega^0=[0,1], \Omega^1=[0,1/2], \Omega^2=[0,1/4]$, 
    and HB-splines have degree $p=2$.}
    \label{fig:Hbase1D}
\end{figure}

\begin{figure}[!tp]
    \centering
    \begin{subfigure}[b]{0.23\linewidth}
    \centering
    \includegraphics[width=\textwidth, trim = 50 30 30 80, clip]{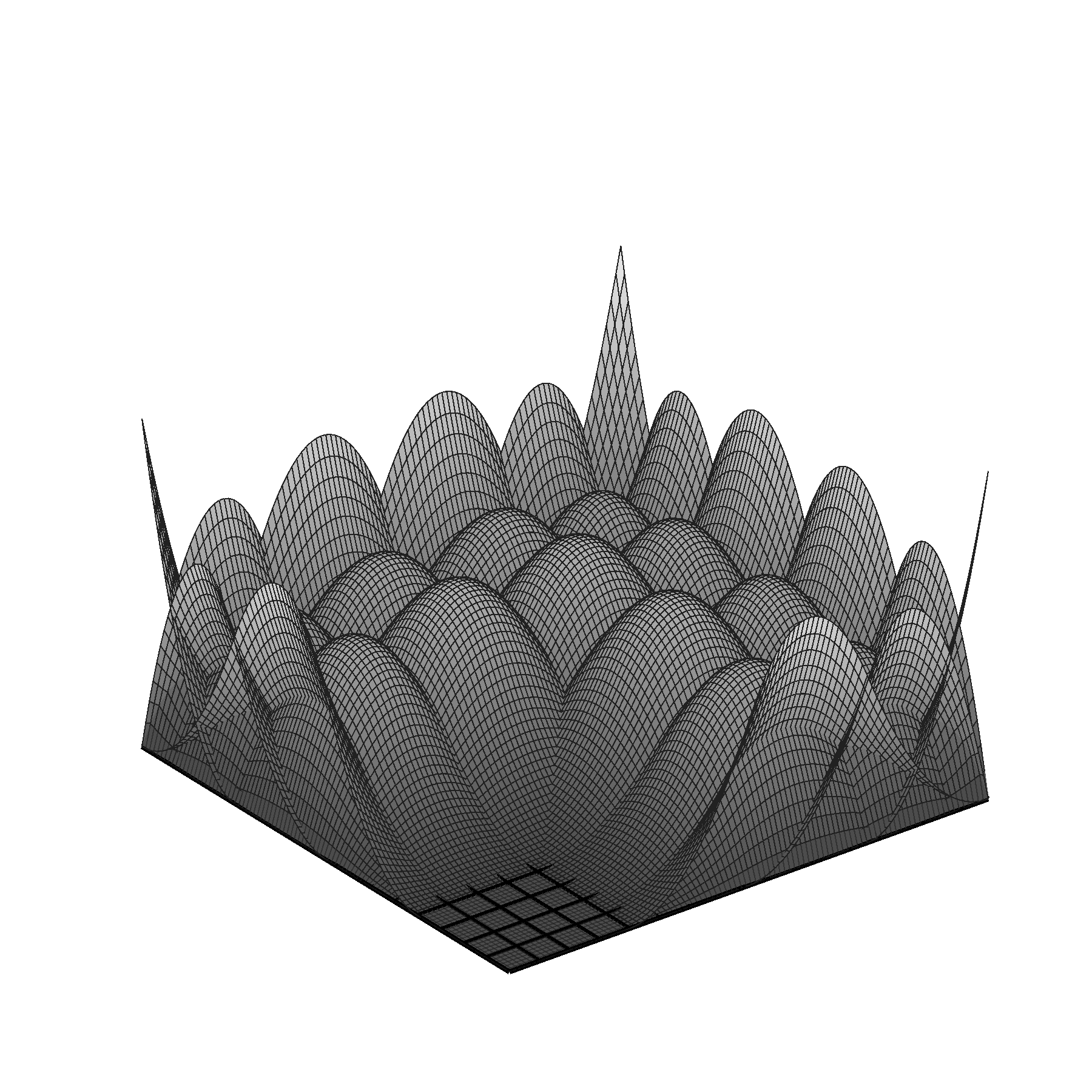}
    \caption{Level 0}
    \end{subfigure}\hfill
    \begin{subfigure}[b]{0.23\linewidth}
    \centering
    \includegraphics[width=\textwidth, trim = 50 30 30 80, clip]{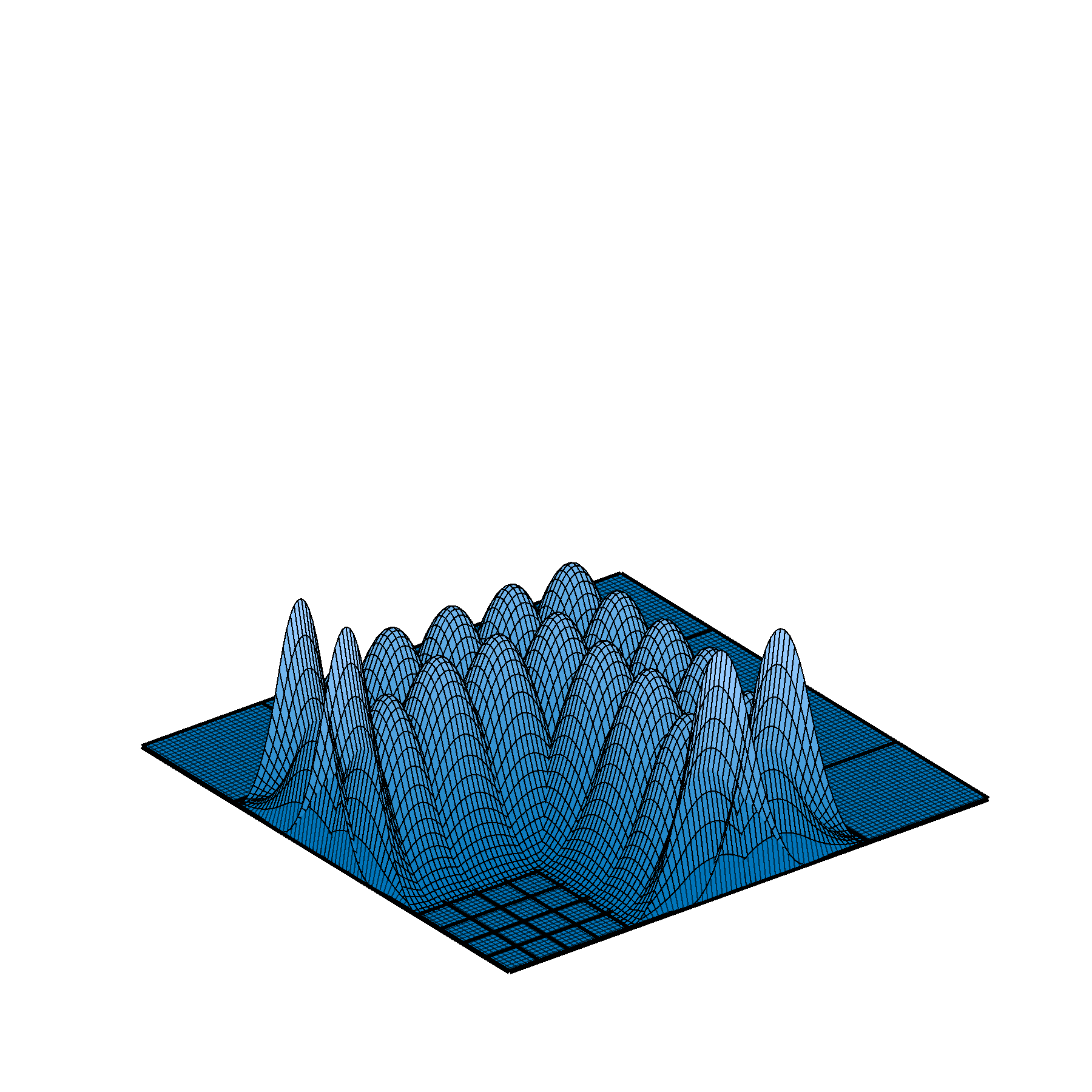}
    \caption{Level 1}
    \end{subfigure}\hfill
    \begin{subfigure}[b]{0.23\linewidth}
    \centering
    \includegraphics[width=\textwidth, trim = 50 30 30 80, clip]{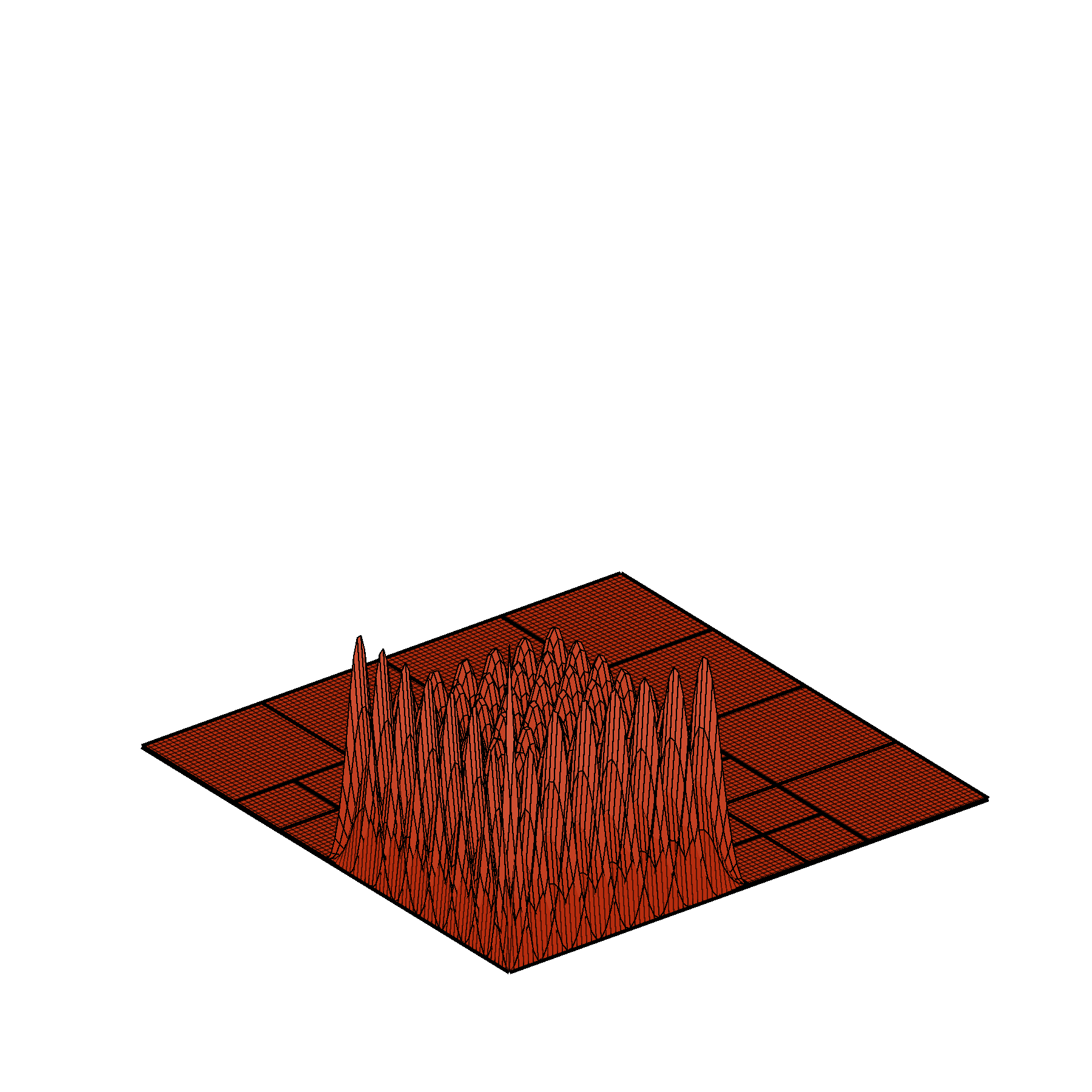}
    \caption{Level 2}
    \end{subfigure}
    \begin{subfigure}[b]{0.23\linewidth}
    \centering
    \includegraphics[width=\textwidth,trim = 50 50 30 30, clip]{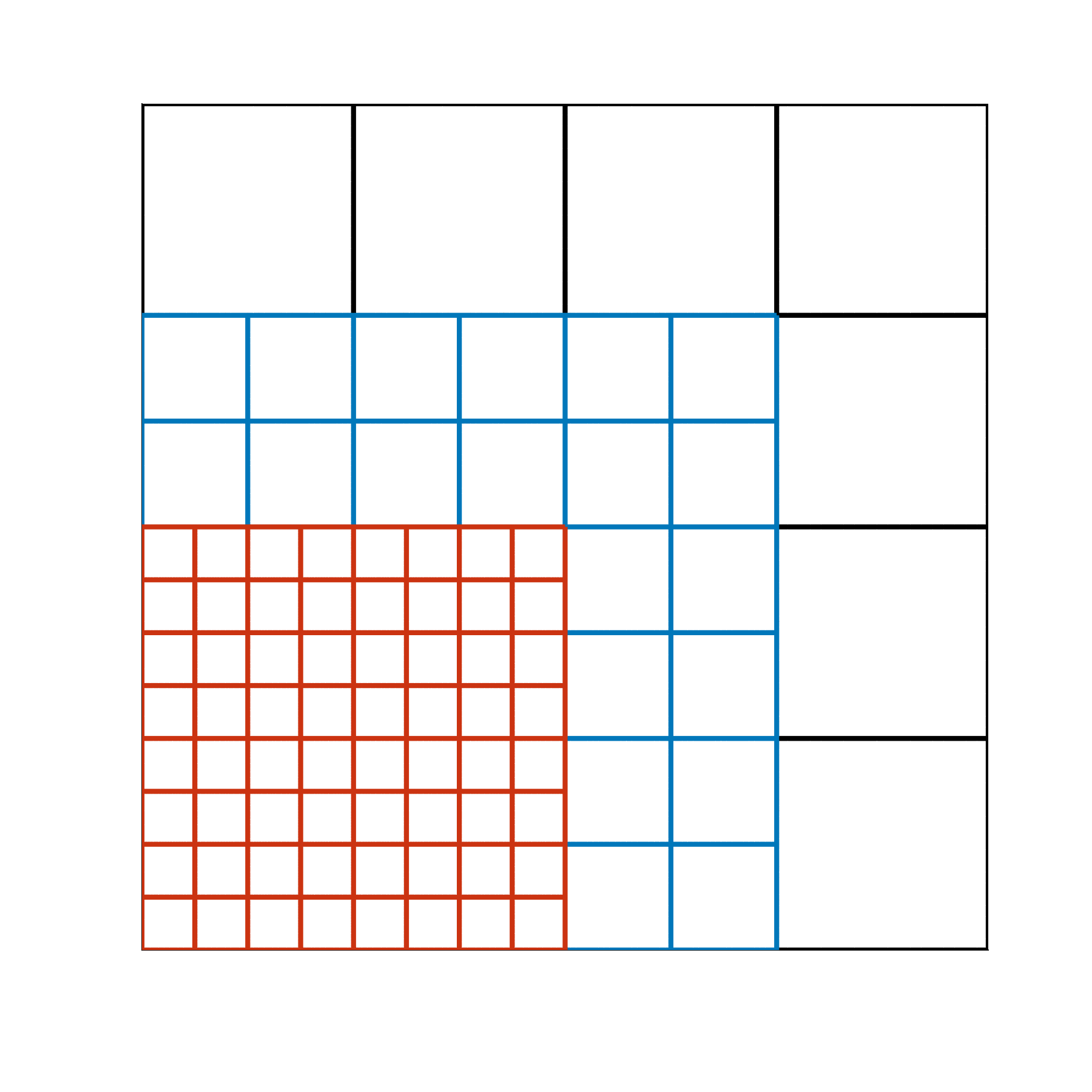}    
    \caption{Hierarchical mesh}
    \end{subfigure}
    \caption{Bivariate Hierarchical basis $\H$ and corresponding mesh $\HM$ for maximum refinement level 
    $\bar{l}-1=2$ with $\Omega^0=[0,1]^2, \Omega^1=[0,3/4]^2, \Omega^2=[0,1/2]^2$.
    Panels (a)-(c): HB-splines functions composing $\H$, separated by level $l$ ($p=2$). 
    Panel (d): hierarchical mesh $\HM$, with meshlines colored according to the maximum level they 
    belong to.}
    \label{fig:Hbase2D}
\end{figure}

The space spanned by the functions in $\H$ is a multilevel B-spline space where each level corresponds 
to a different discretization, allowing local refinements.
We say that the level of an element $Q\in \HM$ is $l$, and we denote it as $\text{lev}(Q)=l$, 
if $Q\in \HM\cap \M^l$.
Examples of HB-splines can be found in Fig.~\ref{fig:Hbase1D} and \ref{fig:Hbase2D}, 
respectively for the univariate and bivariate cases.
Fig.~\ref{fig:Hbase1D} shows a one-dimensional example of HB-splines with $\Omega^0=[0,1], \Omega^1=[0,1/2], \Omega^2=[0,1/4]$,
while Fig.~\ref{fig:Hbase2D} shows a two-dimensional example with $\Omega^0=[0,1]^2, \Omega^1=[0,3/4]^2, \Omega^2=[0,1/2]^2$.
To support the interpretation of these figures, 
we remark that the definition of HB-splines given above allows into $\H$ 
all the B-splines of level $l$ whose support is contained $\Omega^{l}$, possibly 
\emph{overflowing} onto $\Omega^{l+1}$: the only B-splines of level $l$ 
that are excluded are those whose support is \emph{completely contained} in $\Omega^{l+1}$.
This explain why in the right-most panel of Fig.~\ref{fig:Hbase1D} 
only the three left-most B-splines of level $l=0$ (black lines) are not present in $\H$.
Similarly, in Fig.~\ref{fig:Hbase2D} (which is the equivalent of Fig.~\ref{fig:Hbase1D}-right) 
the only portion of domain not containing B-splines of levels $l=0,1$ is the square $[0,1/4]^2$ even though 
$\Omega^1=[0,3/4]^2$ and $\Omega^2=[0,1/2]^2$. 
Being B-splines at different levels of resolutions, hierarchical B-splines are non-negative and have local support;
they also inherit linear independence, while the partition-of-unity property can be recovered 
introducing their truncated version \cite{giannelli_2012,giannelli_2014}. 

\subsection{The combination-technique form of sparse grids}\label{sec:preliminary-sparse-grids}

As already hinted in the introduction, the tensorization required in the previous section
is naturally affected by the so-called \emph{curse of dimensionality} \cite{bellman_1961},
to which sparse grids represent a possible remedy.
In this section we therefore recall the basic derivation of a sparse-grid approximation of a multi-variate function 
(without taking spatial adaptivity into account), following the notation \cite{piazzola2024}; we refer readers to 
\cite{bungartz_2004,wolfers.tempone:smolyak} for a thorough discussion and a broader framing. 
In particular, we will clarify the difference between the two constructions mentioned in the introduction,
namely \emph{hierarchical construction} and the \emph{combination-technique construction}.
  
Let us consider the problem of the approximation of a function
$f:\Omega \subset \mathbb{R}^N\to \mathbb{R}$, with $\Omega=[a_1,b_1]\times\cdots \times [a_N,b_N]$.
Let us then define an index $i_n\in \mathbb{N}$ determining the discretization level for the direction $n$, 
and a non-decreasing function $m:\mathbb{N}\to \mathbb{N}$, called level-to-knots function, 
that links $i_n$ to a number of collocation nodes $m(i_n)$.
Let us now define a set of $m(i_n)$ univariate collocation nodes $\mathcal{T}_{n,i_n}$ in $[a_n,b_n]$ as
\begin{equation*}
    \mathcal{T}_{n,i_n}=\left\{ x_{n,i_n}^{(j_n)} \ : \ j_n=1,...,m(i_n) \right\}.
\end{equation*}
In this paper, we consider $\mathcal{T}_{n,i_n}$ as an equispaced partition of the domain $[a_n,b_n]$; 
other choices are possible, see \eg \cite{piazzola2024}. For efficiency reason, it is recommended 
that the nodes of two levels be nested, that is $\mathcal{T}_{n,i_n}\subseteq \mathcal{T}_{n,j_n}$ if $i_n\leq j_n$:
if $\mathcal{T}_{n,i_n}$ are a uniform partition of $[a_n,b_n]$, nestedness is obtained by employing the \emph{doubling} level-to-knots function,
\begin{equation}\label{eq:doubling}
    m(i)=\begin{cases}
        i & \text{if } i=0,1\\
        2^{i-1}+1 & \text{if } i>1. 
    \end{cases}
\end{equation}
Given a multi-index $\ii=(i_1,...,i_n)\in \mathbb{N}^N$, we define the tensor grid 
\begin{equation*}
\label{eq:tensor_grid}
\mathcal{T}_{\ii}=\bigotimes_{n=1}^N \mathcal{T}_{n,i_n}
\end{equation*}
and we denote with $\mathcal{U}_{\ii}$ an approximation operator for $f$ based on the samples 
$\{ (\xx_j, f(\xx_j)) \}_{\xx_j \in \mathcal{T}_{\ii}}$,
with $\mathcal{U}_{\ii}f=0$ whenever $\exists n\in\{1,...,N\}$ such that $i_n=0$.
Several choices are possible here: for instance, $\mathcal{U}_{\ii}$ 
can be a Lagrangian interpolant as in \cite{piazzola2024}, or piecewise linear interpolant as in \cite{pfluger_2010_arcticle}.   
In this paper, $\mathcal{U}_{\ii}$ are the least-squares-based $N$-variate splines 
introduced in Eq.~\eqref{eq:Ndim-splines}, $\mathcal{U}_{\ii} = \mathcal{P}_{\boldsymbol{D}}$. 
In such setting, some care is required: contrary to Lagrangian or piecewise-linear approaches, 
the number of degrees of freedom of a spline approximation does not depend on the number of collocation points, 
\ie on $|\mathcal{T}_{\ii}|=\prod_{n=1}^N m(i_n)$; they only depend on the degree $p$ and on the mesh $\Xi$. 
However, in a sparse-grid construction it is expected that  $\| \mathcal{U}_{\ii}f -f \|\rightarrow 0$ as $i_n \rightarrow \infty$, 
\ie as the collocation set $\mathcal{T}_{\ii}$ become a more and more refined tensor grid over the domain $\Omega$.  
This is typically the case if $\mathcal{U}_{\ii}$ is a properly built Lagrangian or 
piecewise-linear interpolant, but conversely it is not for our choice
$\mathcal{U}_{\ii} = \mathcal{P}_{\boldsymbol{D}}$ if the mesh $\Xi$
is not refined $i_n \rightarrow \infty$.
Thus, we need to prescribe a suitable rule to refine the mesh $\Xi$ as $i_n \rightarrow \infty$:
the specifics of how this is done will be the core of our adaptive methodology and will be detailed later on, see Eqs.~\eqref{eq:truncated-sparse-grid-v1} and \eqref{eq:ct-proposed-method}.

The next step is to define the \emph{univariate detail operator} for $i_n \geq 1$ as 
\begin{equation*}
\Delta_{n,i_n}=\mathcal{U}_{\ii}-\mathcal{U}_{\ii-\boldsymbol{e}_n},\quad n=1,...,N,
\end{equation*}
where ${\boldsymbol{e}_n}_j=1$ if $j=n$ and 0 otherwise, and the \emph{multivariate detail operator} as 
\begin{equation}\label{eq:pezzo1}
    \Delta_{\ii} =\Delta_{1,i_1} \otimes \cdots \otimes \Delta_{N,i_N} =
    \sum_{\boldsymbol{\alpha}\in \{0,1 \}^N}(-1)^{||\boldsymbol{\alpha}||_1}\mathcal{U}_{\ii-\boldsymbol{\alpha}},
\end{equation}
such that the following equality holds:
\begin{equation}\label{eq:pezzo2}
\mathcal{U}_{\boldsymbol{j}}=\sum_{\ii\leq \boldsymbol{j}}\Delta_{\ii}.
\end{equation}
What leads to the definition of a sparse-grid approximation is the observation that 
under suitable smoothness assumptions for $f$ (at least locally),
$\Delta_{\ii} f$ is small in an appropriate norm for $\|\ii\|_1 \gg 1$, 
and therefore $\Delta_{\ii} f$ will bring a negligible contribution to the approximation 
$\mathcal{U}_{\boldsymbol{j}}$ in Eq.~\eqref{eq:pezzo2}; at the same time,
excluding $\Delta_{\ii} f$ with  $\|\ii\|_1 \gg 1$
from Eq.~\eqref{eq:pezzo2} greatly reduces the number of evaluations of  $f$ to build an approximation.
Upon collecting the multi-indices corresponding to the non-negligible details in a set $\mathcal{I}$,
we thus obtain the already-mentioned \emph{hierarchical form} of a sparse-grid approximation:
\begin{equation}\label{eq:forma_gerarchica}
   \mathcal{U}_{\mathcal{I}}f=
   \sum_{\ii\in \mathcal{I}}\Delta_{\ii}f. 
\end{equation}
Several choices for $\mathcal{I}$ can be made, depending of the smoothness properties of $f$, 
see \eg \cite{piazzola2024,bungartz_2004}. 
In general, a prerequisite to obtaining operators with good approximations properties 
is that the multi-index set $\mathcal{I}$ be \emph{downward closed}, \ie
\begin{equation*}
 \forall \ii\in \mathcal{I}, \ \ii-\boldsymbol{e}_n\in \mathcal{I} \ \forall n=1,...,N \text{ st } i_n>1.
\end{equation*}
This condition codifies the intuitive request that details must be ``stuck on top of each other'' 
respecting the right order, \ie higher-order details cannot be introduced in the approximation 
without having introduced the preceding lower-order ones. A common choice that satisfies
this requirement is 
\begin{equation}
\label{eq:index_set_def}
    \Iset=\left\{ \ii\in \mathbb{N}^{N}_+ \ : \ \sum_{n=1}^N \left(i_n-1\right) \leq w \right\}.
\end{equation}
where $w \in \mathbb{N}$ is a tunable parameter 
(the larger $w$, the more refined and more expensive the approximation).
A modification of this choice will be at the basis of our spatially adaptive methodology.

From an operational point of view, putting Eq.~\eqref{eq:forma_gerarchica} to use requires
introducing basis functions that can span the spaces to which 
$\Delta_{\ii} f$ belong, which could be a non-trivial task,
see \cite{valentin_2022,rehme_2021,valentin_pfluger_opt_2016,valentin_rohrle_bio_2018,rehme:HBsplines-proceedings_2,rehme:HBsplines-proceedings_1} in the context of spline approximations.
The \emph{combination-technique} form of sparse-grid approximations, which we now derive, circumvents this problem.
To obtain it, it is enough to sobstitute 
$\Delta_{\ii}$ in Eq.~\eqref{eq:forma_gerarchica} with the expression in Eq.~\eqref{eq:pezzo1}, thus obtaining
\begin{equation}
\label{eq:combination_technique}
    \mathcal{U}_{\mathcal{I}}f=\sum_{\ii\in \mathcal{I}^*}c_{\ii}\mathcal{U}_{\ii}f,
\end{equation}
where 
\begin{equation}
\label{eq:coefficient_combination_technique}
    c_{\ii}=\sum_{\substack{\boldsymbol{\alpha}\in \{0,1\}^N\\ \ii+\boldsymbol{\alpha}\in \mathcal{I}^*}}(-1)^{||\boldsymbol{\alpha}||_1}
\end{equation}
where $c_{\ii}$ are the \emph{combination-technique coefficients} and $\mathcal{I}^*$ is the \emph{downward-closure} of $\mathcal{I}$, \ie 
the smallest downward-closed multi-index set that includes $\mathcal{I}$. 
The collection of the collocation points where $f$ needs to be evaluated to obtain the 
sparse-grid approximation $\mathcal{U}_{\mathcal{I}}f$, that is
\begin{equation}\label{eq:union-of-tensor-grids}
    \mathcal{S}_{\mathcal{I}}=\bigcup_{\substack{\ii\in\mathcal{I}^*\\ c_{\ii}\neq 0}}\mathcal{T}_{\ii},
\end{equation}
is called a \emph{sparse grid}, and the tensor grids that form it are called 
\emph{component grids}.  
The combination technique form of a sparse-grid approximation in Eq.~\eqref{eq:combination_technique} thus yields 
an approximation of $f$ as a combination of approximations computed on the component grids;
these intermediate approximations are called \emph{component approximations}. 

The performance of a sparse-grid approximation (whether in hierarchical or combination-technique form)
is better than that of the approximation over the initial tensor grid in Eq.~\eqref{eq:pezzo2} 
in the sense that a slight worsening in accuracy is counterbalanced by a strong reduction of the number of 
evaluations of $f$ needed to obtain the approximation.
Moreover, the combination-technique form is computationally advantageous since it splits the
approximation problem into several smaller problems, that can be parallelized in a straightforward way.

\begin{figure}[!t]
\centering
\begin{subfigure}[b]{0.42\textwidth}
    \centering
    \includegraphics{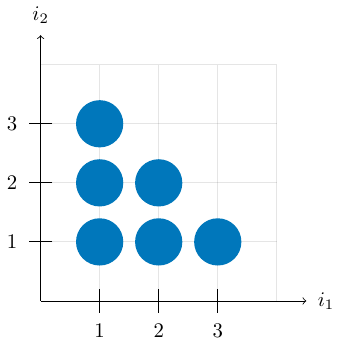}
    \caption{Multi-index set $\Iset$, $w=2$.}
\end{subfigure}
\hfill
\begin{subfigure}[b]{0.52\textwidth}
    \centering
    \includegraphics{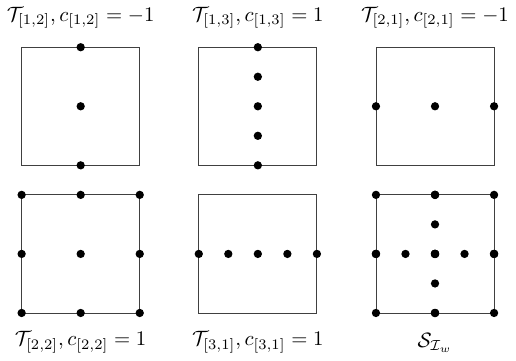}
    \caption{Sparse grid (bottom-right panel), as a union of the tensor grids whose coefficients is not 
    zero. In particular, $c_{[1,1]}=0$, and therefore the corresponding grid
    (which would be a single point, namely the midpoint of the domain) does not contribute to the final grid.}
\end{subfigure}
\caption{Construction of a sparse grid.}
\label{fig:comb_fig}
\end{figure}

The sparse grid in combination-technique form obtained from the multi-index set $\Iset$ with $w=2$ 
is shown in Fig.~\ref{fig:comb_fig} as an example. 
Specifically, Fig.~\ref{fig:comb_fig}-(a) shows the multi-index set $\Iset$, 
while Fig.~\ref{fig:comb_fig}-(b) shows the sparse grid (bottom-right panel, cf. Eq.~\eqref{eq:union-of-tensor-grids}) 
and its component grids (remaining panels), 
together with the corresponding combination-technique coefficients 
from Eq.~\eqref{eq:coefficient_combination_technique}. 

\section{Spatially adaptive sparse-grid approximation with HB-splines}\label{sec:method}

\subsection{A suitable multi-index set for creating spatially adaptive sparse grids}

\begin{figure}[!t]
\centering
    \begin{subfigure}[b]{.23\textwidth}
    \centering
        \includegraphics{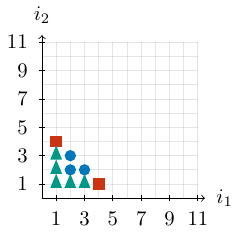}
        \caption{$\mathcal{I}_{3,2}$}
    \end{subfigure}\hfill
    \begin{subfigure}[b]{.23\textwidth}
    \centering
        \includegraphics{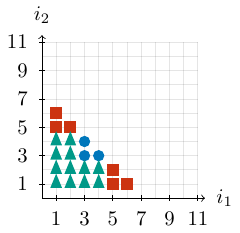}
        \caption{$\mathcal{I}_{5,3}$}
    \end{subfigure}\hfill
    \begin{subfigure}[b]{.23\textwidth}
    \centering
        \includegraphics{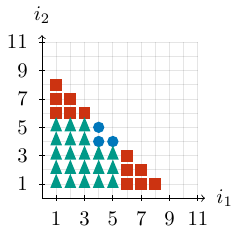}
        \caption{$\mathcal{I}_{7,4}$}
    \end{subfigure}\hfill
    \begin{subfigure}[b]{.23\textwidth}
    \centering
        \includegraphics{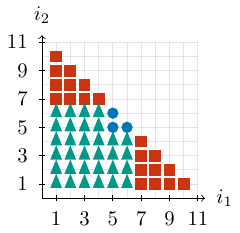}
        \caption{$\mathcal{I}_{9,5}$}
    \end{subfigure}\\ \vspace{10pt}
    \begin{subfigure}[b]{.23\textwidth}
    \centering
        \includegraphics{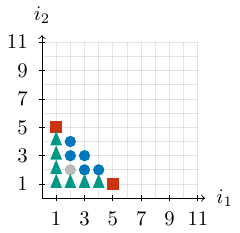}
        \caption{$\mathcal{I}_{4,2}$}
    \end{subfigure}\hfill
    \begin{subfigure}[b]{.23\textwidth}
    \centering
        \includegraphics{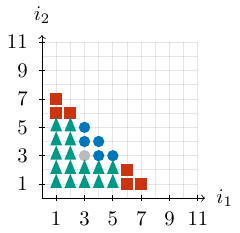}
        \caption{$\mathcal{I}_{6,3}$}
    \end{subfigure}\hfill
    \begin{subfigure}[b]{.23\textwidth}
    \centering
        \includegraphics{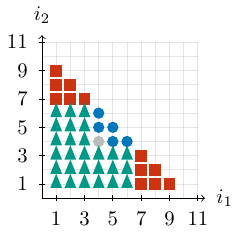}
        \caption{$\mathcal{I}_{8,4}$}
    \end{subfigure}\hfill
    \begin{subfigure}[b]{.23\textwidth}
    \centering
        \includegraphics{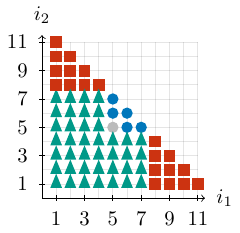}
        \caption{$\mathcal{I}_{10,5}$}
    \end{subfigure}
    \caption{Index sets $\Iset$ and their truncations $\mathcal{I}_{w,\tau}$ for different choices of $w,\tau$ and $N=2$. Specifically: indices in $\mathcal{I}_{w,\tau}$ are marked with circles 
    (blue if their combination-technique coefficient in Eq.~\eqref{eq:coefficient_combination_technique} is non-zero; gray otherwise);
    indices in $\mathcal{I}_{w,\tau}^* \setminus \mathcal{I}_{w,\tau}$ (\ie the indices needed to make $\mathcal{I}_{w,\tau}$ downward-closed) are marked with triangles;
    indices in $\Iset \setminus \mathcal{I}_{w,\tau}^*$ are marked with squares.}
    \label{fig:index_sets}
\end{figure}

We are now in the position to introduce a spatially adaptive sparse-grid approximation in com\-bi\-na\-tion-technique form,
suitably adjusting the so-called \emph{split method} proposed in \cite{obersteiner2021} for the goal of spatially adaptive sparse-grid quadrature.
The first step is to introduce a suitable multi-index set, that modifies the set $\Iset$ in Eq.~\eqref{eq:index_set_def} by 
introducing a so-called \emph{truncation parameter} $\tau \in \mathbb{N}_+$ to remove from $\Iset$ those indices whose smallest component is ``too small'',
see Fig.~\ref{fig:index_sets}:
\begin{equation}\label{eq:truncations_set}
\mathcal{I}_{w,\tau}=\left\{ \ii\in \mathbb{N}_+^N \ : \ii \in \Iset, i_n \geq \tau  \, \forall n \right\}.
\end{equation}
%
We now state two important facts about the truncated sets $\mathcal{I}_{w,\tau}$:
\begin{enumerate}
  \item The multi-index sets $\mathcal{I}_{w,\tau}$ and $\mathcal{I}_{w+N,\tau+1}$ contain the same number of multi-indices.
    In particular, given $w_0$ and $\tau_0$, the multi-indices in $\mathcal{I}_{w_0+ kN,\tau_0+k}$ 
    for $k \in \mathbb{N}$ can be obtained by adding $k$ to each component of the multi-indices in $\mathcal{I}_{w_0,\tau_0}$:
    \[
    \ii \in \mathcal{I}_{w_0,\tau_0} \iff \ii+ k \boldsymbol{1} \in \mathcal{I}_{w_0 +kN,\tau_0 +N}, 
    \]
    where $\boldsymbol{1}$ denotes the multi-index whose components are all equal to $1$, $\boldsymbol{1}=[1,\,1,\,\ldots] \in \mathbb{N}^N$.

  \item The combination-technique coefficients in Eq.~\eqref{eq:coefficient_combination_technique}
    for $\ii \in \mathcal{I}_{w,\tau}$ and  $\ii+ \boldsymbol{1} \in \mathcal{I}_{w+N,\tau+1}$ are identical,
     $c_{\ii+\boldsymbol{1}}=c_{\ii}$.
\end{enumerate}
In particular, we introduce the notation
\[
\mathcal{I}_{w_0,\tau_0,k} := \mathcal{I}_{w_0+ kN,\tau_0+k}.
\] 
The two rows of multi-index sets shown in Fig.~\ref{fig:index_sets} are actually two sequences of multi-index sets $\{\mathcal{I}_{w_0,\tau_0,k}\}_{k \geq 0}$,
obtained respectively with $w_0=3, \tau_0=2$ (top row) and $w_0=4,\tau_0=2$ (bottom row),
and $k=0,\ldots,3$.

\begin{figure}[!t]
    \centering
    \begin{subfigure}{0.23\textwidth}
    \centering
        \includegraphics{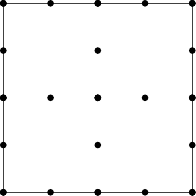}
        \caption{$\mathcal{S}_{\mathcal{I}_{3,2,0}}$}
    \end{subfigure}\hfill
    \begin{subfigure}{0.23\textwidth}
    \centering
        \includegraphics{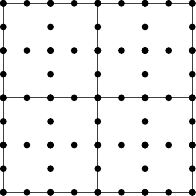}
        \caption{$\mathcal{S}_{\mathcal{I}_{3,2,1}}$}
    \end{subfigure}\hfill
    \begin{subfigure}{0.23\textwidth}
    \centering
        \includegraphics{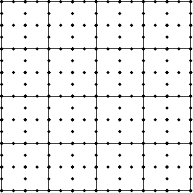}
        \caption{$\mathcal{S}_{\mathcal{I}_{3,2,2}}$}
    \end{subfigure}\hfill
    \begin{subfigure}{0.23\textwidth}
    \centering
        \includegraphics{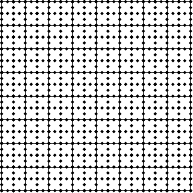}
        \caption{$\mathcal{S}_{\mathcal{I}_{3,2,3}}$}
    \end{subfigure}\\ \vspace{10pt}
    \begin{subfigure}{0.23\textwidth}
    \centering
        \includegraphics{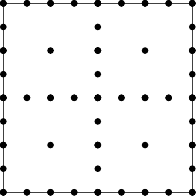}
        \caption{$\mathcal{S}_{\mathcal{I}_{4,2,0}}$}
    \end{subfigure}\hfill
    \begin{subfigure}{0.23\textwidth}
    \centering
        \includegraphics{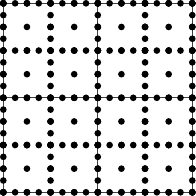}
        \caption{$\mathcal{S}_{\mathcal{I}_{4,2,1}}$}
    \end{subfigure}\hfill
    \begin{subfigure}{0.23\textwidth}
    \centering
        \includegraphics{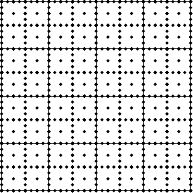}
        \caption{$\mathcal{S}_{\mathcal{I}_{4,2,2}}$}
    \end{subfigure}\hfill
    \begin{subfigure}{0.23\textwidth}
    \centering
        \includegraphics{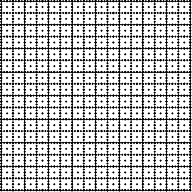}
        \caption{$\mathcal{S}_{\mathcal{I}_{4,2,3}}$}
    \end{subfigure}
    \caption{Sparse grids $\Skunif$ for the sparse-grid operators $\Ukunif$ with multi-index sets $\mathcal{I}_{3,2,k}$ (top row) and $\mathcal{I}_{4,2,k}$ (bottom row); the multi-index set generating each sparse grid is
    shown in the corresponding panel of Fig.~\ref{fig:index_sets}. The initial stencils (a,e) are locally replicated on the dyadically subdivided domain partitions (black lines) of the different sparse grids (b-d, f-h).}
    \label{fig:Sk-grids}
\end{figure}

Consider now the sparse-grid approximation
\begin{equation}\label{eq:truncated-sparse-grid-v1}
\mathcal{U}_{\mathcal{I}_{w_0,\tau_0,k}^*} f= \sum_{\ii \in \mathcal{I}_{w_0,\tau_0,k}^*} \Delta_{\ii} f = \sum_{\ii \in \mathcal{I}_{w_0,\tau_0,k}^*} c_{\ii} \mathcal{U}_{\ii} f,
\quad
c_{\ii}=\sum_{\substack{\boldsymbol{\alpha}\in \{0,1\}^N\\ \ii+\boldsymbol{\alpha}\in \mathcal{I}^{*}_{w_0,\tau_0,k}}}(-1)^{||\boldsymbol{\alpha}||_1},    
\end{equation}
where $\mathcal{U}_{\ii}$ are spline approximations over the mesh obtained by $k$ dyadic refinements of 
$\Omega$ (see Fig.~\ref{fig:Sk-grids}).
The hierarchical form of this sparse grid is built on the downward-closed set $\mathcal{I}_{w_0,\tau_0,k}^*$, 
so we can expect that the sequence of operators $\mathcal{U}_{\mathcal{I}_{w_0,\tau_0,k}^*}$ 
has at least ``some'' approximation power as $k$ increases, since it is a minor modification of the classical construction $\mathcal{U}_{\mathcal{I}_{w}}$. 

Moreover, it is easy to verify that 
if $c_{\ii} \neq 0$ then $\ii \in \mathcal{I}_{w_0,\tau_0,k}$ (\ie coefficients of the multi-indices that are in the closure set $\mathcal{I}_{w_0,\tau_0,k}^*$ but not 
in the original one $\mathcal{I}_{w_0,\tau_0,k}$ are necessarily zero), see again Fig.~\ref{fig:index_sets}.
Therefore the sparse-grid approximation operator in combination-technique form where the summation runs only on the original, non-downward-closed, $\mathcal{I}_{w_0,\tau_0,k}$, \ie
\[
\Ukunif = \sum_{\ii \in \mathcal{I}_{w_0,\tau_0,k}} c_{\ii} \mathcal{U}_{\ii},
\quad
c_{\ii}=\sum_{\substack{\boldsymbol{\alpha}\in \{0,1\}^N\\ \ii+\boldsymbol{\alpha}\in \mathcal{I}_{w_0,\tau_0,k}}}(-1)^{||\boldsymbol{\alpha}||_1}.
\]
is a valid expression and has the same approximation power of $\mathcal{U}_{\mathcal{I}_{w_0,\tau_0,k}^*}$. 
Furthermore, in view of the two facts stated above, the number of multi-indices with non-zero combination-technique coefficients are the same for every $k$,
and the combination-technique coefficient of corresponding indices $\ii, \ii+ k \boldsymbol{1}$ is also the same. 
Therefore,  we can introduce an ordering of these multi-indices, $\mathcal{I}_{w_0,\tau_0,0}^{\text{nz}} = \{ \ii \in \mathcal{I}_{w_0,\tau_0,0} : c_{\ii} \neq 0 \} = \{\ii_1,...,\ii_s\}$, 
and rewrite $\Ukunif$ as 
\begin{equation}\label{eq:ct-uniform-method}
\Ukunif =\sum_{j=1}^sc_{\ii_j + k\boldsymbol{1}}\mathcal{U}_{\ii_j + k\boldsymbol{1}},
\quad
c_{\ii_j+ k\boldsymbol{1}}=\sum_{\substack{\boldsymbol{\alpha}\in \{0,1\}^N\\ \ii_j+\boldsymbol{\alpha}\in \mathcal{I}_{w_0,\tau_0}}}(-1)^{||\boldsymbol{\alpha}||_1}.
\end{equation}
Fig.~\ref{fig:Sk-grids} shows the sparse grids $\Skunif$ 
(\ie the set of collocation nodes where $f$ needs to be evaluated to build $\Ukunif$),
corresponding to the choices $w_0=3, \tau_0=2$ (top row) and $w_0=4,\tau_0=2$ (bottom row), \ie the sparse grids generated by the multi-index sets shown in Fig.~\ref{fig:index_sets},
upon choosing equispaced univariate collocation nodes and the doubling level-to-knots function $m(i)$, cf. Eq.~\eqref{eq:doubling}.

In practice, when presenting our numerical results we focus on the choice $w_0=N+1, \tau_0=2$ (top row of Fig.~\ref{fig:Sk-grids} for $N=2$), in which case $s=N+1$ and the expression for $\Ukunif$ 
simplifies to 
\begin{equation*}\label{eq:final-ct-proposed}
\Ukunif   = \mathcal{U}_{(\tau_0+k)\boldsymbol{1}} + \sum_{n=1}^N \Delta_{(\tau_0+k)\boldsymbol{1}+\boldsymbol{e}_n}
 = (1-N)\mathcal{U}_{(\tau_0+k)\boldsymbol{1}} + \sum_{n=1}^N \mathcal{U}_{(\tau_0+k)\boldsymbol{1}+\boldsymbol{e}_n}, 
\end{equation*}
\ie a tensor-grid approximation $\mathcal{U}_{(\tau_0+k)\boldsymbol{1}}$ plus $N$ one-dimensional detail corrections, one per direction of the domain. 
This is the most basic form of sparse-grid approximation, which confirms that $\Ukunif$ has indeed ``some approximation power''.

Crucially, having chosen equispaced univariate collocation nodes and the doubling level-to-knots function $m(i)$, choosing $\tau_0 \geq 2$ yields that the sparse grids $\Skunif$ have a ``fractal'' structure, \ie they are intuitively obtained by taking $k$ dyadic subdivisions of the domain 
and replicating in each subdomain a basic stencil of collocation nodes, namely $\mathcal{S}_{\mathcal{I}_{w_0,\tau_0,0}}$; this is clearly visible in Fig.~\ref{fig:Sk-grids}. 

Informally, the idea for our spatially adaptive approximation is therefore to replace the $s$ component grids used to build $\Ukunif$ with  
grids that are locally zoomed in/out to the most appropriate level of refinement $k$ on each element of a partition of $\Omega$, as required by a suitable marking strategy.
We formalize how to construct this approximation for a given partition of $\Omega$ in the next Sec.~\ref{sec:local-construction}; the specifics of how to generate the partition is 
discussed in the following Sec.~\ref{sec:algorithm}.

\subsection{Spatially adaptive sparse grids given a subdivision of the domain}\label{sec:local-construction}

\begin{figure}[!t]
{
    \begin{subfigure}[b]{0.48\textwidth}
    \centering
    \includegraphics{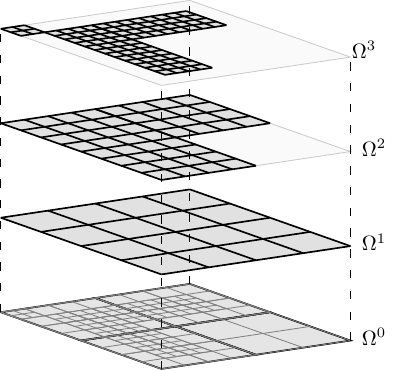}
    \caption{Hierarchy of meshes}
    \end{subfigure}\hfill
    \begin{subfigure}[b]{0.48\textwidth}
    \centering
    \includegraphics{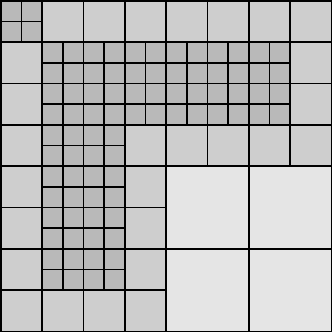}
    \caption{Hierarchical mesh $\HM$}
    \end{subfigure}\vspace{10pt}
        \begin{subfigure}[b]{0.48\textwidth}
    \centering
    \includegraphics{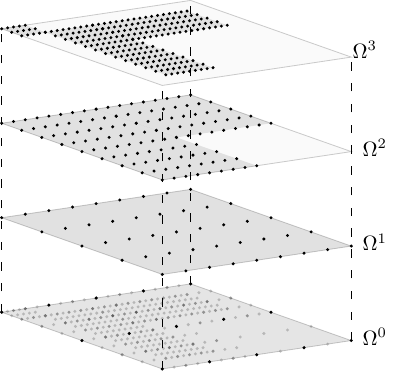}
    \caption{Hierarchy of grids}
    \end{subfigure}\hfill
    \begin{subfigure}[b]{0.48\textwidth}
    \centering
    \includegraphics{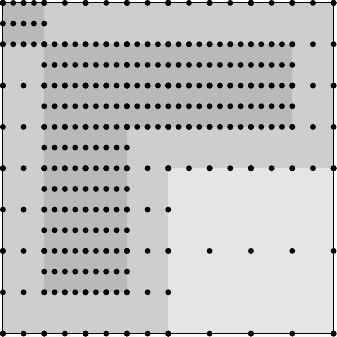}
    \caption{Final component grid ${\mathcal{G}_j}$ for $\ii_j=[3,2]$}
    \end{subfigure}
    }
    \caption{Sequence of domains $\dom$ (a) and (c), resulting hierarchical mesh (b), and spatially adaptive component grid (d).}
    \label{fig:hirarchical_sparse_grids}
\end{figure}

To formalize the idea just introduced, let us consider a collection of nested subdomains of $\Omega$, 
as in Sec.~\ref{sec:HBsplines},
$\dom=\{\Omega=\Omega^0\supseteq \Omega^1\supseteq..\supseteq\Omega^{\bar l}=\emptyset\}$, 
where each $\Omega^l$ is a closed union of hypercubes 
chosen (according to a suitable marking strategy, discussed in Sec.~\ref{sec:algorithm})
from those obtained by dyadically splitting $l-1$ times the squares (hypercubes) composing $\Omega$,
see \eg Fig.~\ref{fig:hirarchical_sparse_grids}-(a)-(b).
Next, take the sequence of sparse grids $\mathcal{S}_{\mathcal{I}_{w_0,\tau_0,0}},\ldots, \mathcal{S}_{\mathcal{I}_{w_0,\tau_0,\bar{l}-1}}$
and the corresponding sets of component grids 
$\{\mathcal{T}_{\ii_j + l\boldsymbol{1}}, j=1\ldots,s\}_{l=0}^{\bar{l}-1}$.
We define the spatially adaptive sparse grid $\Sr$ 
as the union of $s$ component grids, one for each elementary multi-index $\ii_j \in \mathcal{I}_{w_0,\tau_0,0}^{\text{nz}}$. 
The $j$-th such grid, $\mathcal{G}_{j}$, corresponding to $\ii_j$, is defined locally, in a subdomain-by-subdomain fashion, as the restriction on such subdomain 
of one of the tensor grids $\{\mathcal{T}_{\ii_j + l\boldsymbol{1}} \}_{l=0}^{\bar{l}-1}$ as follows:
\begin{equation*}
\label{eq:restriction_grid}
{\mathcal{G}_{j}}_{\big|_{\Omega^{l}\setminus \Omega^{l+1}}}:={\mathcal{T}_{\ii_j+l\boldsymbol{1}}}_{\big|_{\Omega^{l}\setminus \Omega^{l+1}}}, \qquad l=0,...,\bar{l}-1, \quad j=1,...,s,
\end{equation*}
where, with a slight abuse of notation, we write ${\mathcal{G}_j}_{\big|_{\Omega^{l}\setminus \Omega^{l+1}}}$ to signify the restriction of $\mathcal{G}_j$ to the portion of domain
indicated by $\Omega^{l}\setminus \Omega^{l+1}$
instead of the more formally correct $\mathcal{G}_j \cap \{\Omega^{l}\setminus \Omega^{l+1}\}$,
and similiarly for $\mathcal{T}_{\ii_j+l\boldsymbol{1}}$. 
As anticipated, the final spatially adaptive sparse grid is
\begin{equation}
\label{eq:sparse_superposition}
\Sr:=\bigcup_{j=1}^s\mathcal{G}_j.
\end{equation}
In other words, every component grid covers the entire domain with different local discretization levels, given by the hierarchy of the subdomains $\dom$. 
Fig.~\ref{fig:hirarchical_sparse_grids} shows an example of a sequence of subdomains $\dom$ and how this generates the component grid ${\mathcal{G}_j}$ for $\ii_j=[3,2]$:
specifically, $\mathcal{G}_j$ is identical 
to the tensor grid ${\cal T}_{[4,3]} = {\cal T}_{[3,2]+ 1[1,1]}$  if restricted to $\Omega^1\setminus \Omega^2$,
to the tensor grid ${\cal T}_{[5,4]} = {\cal T}_{[3,2]+ 2[1,1]}$  if restricted to $\Omega^2\setminus \Omega^3$, and finally 
to the tensor grid ${\cal T}_{[6,5]} = {\cal T}_{[3,2]+ 3[1,1]}$  if restricted to $\Omega^3$.

Correspondingly, we can define a spatially adaptive sparse-grid approximation in combination technique by using Eq.~\eqref{eq:ct-uniform-method}, \ie 
\begin{equation}
\label{eq:ct-proposed-method}
    \Ur f=\sum_{j=1}^sc_{\ii_j}\mathcal{U}_{j}f;
\end{equation}
where $\mathcal{U}_{j}$ are hierarchical spline approximations over the mesh $\HM$ induced by $\dom$, 
see Eq.~\eqref{eq:mesh-gerarchica}, each computed using the collocation nodes of the 
corresponding grid $\mathcal{G}_j$ (see Sec.~\ref{sec:algorithm});
the combination technique coefficients are computed in the same way as in Eq.~\eqref{eq:ct-uniform-method}. Note that all ${\cal U}_j$ share the same spline space defined over the mesh $\HM$. 

\begin{figure}[!t]
\centering
    \begin{subfigure}[b]{0.23\textwidth}
    \centering
    {
    \includegraphics{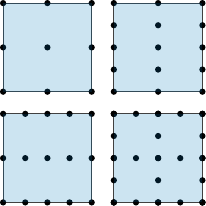}
    }
    \caption{step 0}
    \end{subfigure}\hfill
    \begin{subfigure}[b]{0.23\textwidth}
    \centering
    {
    \includegraphics{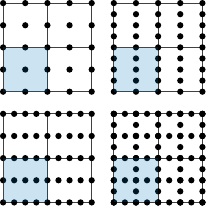}
    }
    \caption{step 1}
    \end{subfigure}\hfill
    \begin{subfigure}[b]{0.23\textwidth}
    \centering
    {
    \includegraphics{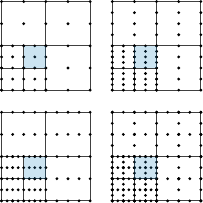}
    }
    \caption{step 2}
    \end{subfigure}\hfill
        \begin{subfigure}[b]{0.23\textwidth}
    \centering
    {
    \includegraphics{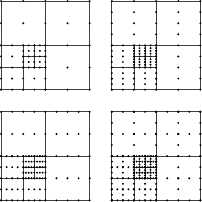}
    }
    \caption{step 3}
    \end{subfigure}
    
    \caption{Spatially adaptive combination technique corresponding to the multi-index sets of Fig.~\ref{fig:index_sets} (first row). For every step, the lower-right panel shows the sparse grid obtained as superposition of the three component grids in the other three panels.}
    \label{fig:locally_adaptive_grid}
\end{figure}

The final result is visible in Fig.~\ref{fig:locally_adaptive_grid}, where the subfigures (a)-(d) show a refinement steps $l=0,\ldots,3$ of a spatially adaptive sparse grid. 
For every subfigure, the lower-right panel shows the sparse grid $\Sr$, while the other three panels show the component grids ${\cal G}_j$. 
The highlighted area at step $l$ corresponds to the subdomain $\Omega^{l+1}$ that is refined to obtain the grids at the following step. 
In detail, we start with $\Omega^0=\Omega$, such that the first refinement step (which considers a tassellation with $l-1=0$ dyadic splittings of $\Omega^0$), 
necessarily marks all the domain for refinement, $\Omega^1=\Omega^0$ (cf. subfigure (a));
$\Omega^2$ is then obtained by considering $l-1=1$ dyadic splittings of $\Omega^1$, \ie by picking a selection of squares with side length $\frac{1}{2}$ (in our example the bottom-left one
is selected, cf. subplot (b)); the following step then obtains $\Omega^3$ from a dyadic splitting of $\Omega^2$, \ie squares with side length $\frac{1}{4}$
(in our example the top-right corner of $\Omega^2$, subplot (c)); the final grid is then shown in subplot (d).

\subsection{Operative details: marking strategy and computation of component approximations}\label{sec:algorithm}

Two tasks are still required to make Eq.~\eqref{eq:ct-uniform-method} operational: defining a marking strategy to define $\dom$ and proposing a practical formula to compute the component approximations $\mathcal{U}_j$.
Following a classical \emph{estimate-mark-refine} approach, our marking strategy selects for refinement all elements in which a suitable error estimator, detailed below, is above a certain tolerance.
As for the component approximations $\mathcal{U}_j$, they are computed by a least-squares approach: this is motivated by the fact that, due to the local refinement nature of the algorithm,
there is in general no guarantee that the dimension of the hierarchical spline space defined over $\HM$ and the number of 
collocation nodes of the different grids $\mathcal{G}_j$ coincide, which means that interpolation is not a viable option.
The final algorithm is summarized in Alg.~\ref{alg:adaptive_interpolation}, which we now detail.

Our iterative algorithm starts with a multi-index set ${\cal I}_{w_0,\tau_0}$ and the corresponding coarse sparse grid $\Sr$, with $\dom=\{\Omega^0=\Omega,\Omega^1=\emptyset\}$, 
a tensor-product spline mesh $\M^0$ without internal knots and the corresponding hierarchical basis $\cal H$. 
At each iteration of the algorithm, we compute the errors of the approximation of the previous step at the collocation nodes, that is
\begin{equation}
\label{eq:pointwise}
    \varepsilon (\boldsymbol{x})=\left|\Ur f(\boldsymbol{x})-f(\boldsymbol{x}) \right|, \hspace{20pt} \boldsymbol{x} \in \Sr.
\end{equation}
The elements containing at least one collocation node where a given tolerance $tol$ is exceeded are marked for refinement, that is, each $\Omega^l$ is updated as follows
\begin{equation}
\label{eq:marked_elements}
{\Omega}^{l,new}={\Omega}^{l,old}\cup \bigcup_{Q\in E^l} \overline{Q}, \qquad E^l:=\{Q\in \HM:\,\mbox{lev}(Q)=l-1 \,\wedge\, \exists \boldsymbol{x}\in \Sr\cap \overline{Q}\, \hbox{with}\, \varepsilon (\boldsymbol{x})\geq tol\}.
\end{equation}
Then, the hierarchical mesh and space and the spatially adaptive sparse grid are updated according to the new $\dom$. Note that using the same sequence $\dom$ for the construction of both the sparse grid and the mesh (and space) guarantees that the increase of the space dimension and of the collocation nodes are closely related, avoiding that the refinement of the sparse grid is not supported by a suitable refinement of the space, and vice versa. 
Then, we compute the least squares approximations ${\cal U}_jf$ based on the nodes of each of the component grids ${\cal G}_j$, $j=1,...,s$ with $c_{\boldsymbol{i}_j}\neq 0$ in the hierarchical space. More precisely,
\begin{equation}
\label{eq:least_squares}
{\cal U}_jf=\sum_{B\in \H} \lambda_BB, \quad (\lambda_B)_{B\in \H}=\hbox{argmin}_{(\gamma_B)_{B\in \H}} \sum_{\boldsymbol{x}\in {\cal G}_j}\left\vert \sum_{B\in \H} \gamma_BB(\boldsymbol{x})-f(\boldsymbol{x})\right\vert^2.
\end{equation}
Finally, these approximations are combined according to Eq.~\eqref{eq:ct-proposed-method}
to obtain the updated approximation $\Ur$. Note that the evaluations of the HB-splines needed for computing the least-squares approximations and the errors 
in Eq.~\eqref{eq:pointwise} at the following iteration are done at the same collocation nodes, allowing to keep the computational cost limited. 
Finally, we recall that the component approximations of $\Ur$
can be computed in parallel, which is one of the advantages of the proposed methodology.

\begin{algorithm}[!t]
\caption{Spatially adaptive combination technique of least-squares}\label{alg:adaptive_interpolation}
    \textbf{Input}
    \begin{itemize}
    \itemsep-0.5em 
    \item $\Omega, f:\Omega\rightarrow \mathbb{R}$: domain and function to be approximated 
    \item $w_0$: initial sparse grid level
    \item $\tau_0$: initial truncation parameter
    \item $p$: spline degree
    \item $tol, \bar{l}$: tolerance and maximum number of hierarchical levels
    \end{itemize}
    \textbf{Output}
    \begin{itemize}
    \item $\Ur f$: approximation of $f$ according to Eq.~\eqref{eq:ct-proposed-method}
    \end{itemize}
    \begin{algorithmic}[1]
    \State Initialize $\dom=\{\Omega^0,\Omega^1\}$ with $\Omega^0=\Omega$, and $\Omega^1=\emptyset$.
    \State Initialize $\H$ as the B-splines of degree $p$ on the tensor-product mesh $\HM$ without internal knots.
    \State Define 
    ${\cal I}_{w_0,\tau_0}$ as in Eq.~\eqref{eq:truncations_set} of level $w_0$ and truncation parameter $\tau_0$.
    \State \label{line:sg}Initialize ${\cal G}_{j}={\cal T}_{\boldsymbol{i}_j},\ \boldsymbol{i}_j\in \mathcal{I}_{w_0,\tau_0,0}^{\text{nz}}$ 
    \State \label{line:reduced} 
    Generate $\Sr$ according to Eq.~\eqref{eq:sparse_superposition}.
    \State \label{line:approx1}Compute the approximation $\Ur$
    according to Eq.~\eqref{eq:ct-proposed-method} and Eq.~\eqref{eq:least_squares}.
    \State \label{line:eval}Compute the pointwise error $\varepsilon$ at the nodes in $\Sr$ as in Eq.~\eqref{eq:pointwise}.
    \While{$\exists\ \boldsymbol{x}\in \Sr:\, \varepsilon(\boldsymbol{x})\geq tol$ $\land$ $\vert \dom\vert-1<\bar{l}$} \label{line:convergence}
    \State \label{line:selection_element} Mark the elements to be refined by defining, as in Eq.~\eqref{eq:marked_elements}, $E^l$ for $l=1,...,|\dom|-1$.
    \For{every level $l=1,\dots,|\dom|-1$}
    \For{every element $Q\in E^{l}$}
        \For{$j=1,\ldots,s$}
        \State \label{line:local_index}Compute the local multi-index as $\boldsymbol{i}_j+l\boldsymbol{1}$.
        \State \label{line:new_points}Compute the tensor grid ${{\cal T}_{\boldsymbol{i}_j+l\boldsymbol{1}}}_{\big|_{\overline{Q}}}$.
        \State Update as ${\cal G}_j={\cal G}_j\cup {{\cal T}_{\boldsymbol{i}_j+l\boldsymbol{1}}}_{\big|_{\overline{Q}}}$.
        \EndFor 
    \EndFor
    \State\label{line:update} Update ${\Omega^{l}}=\Omega^{l}\cup \bigcup_{Q\in E^l}\overline{Q}$.
    \EndFor
    \State \label{line:reduction}Update $\Sr$ according to Eq.~\eqref{eq:sparse_superposition}.
    \State \label{line:refinement}Refine the spline mesh $\HM$ and the hierarchical basis $\H$ according to the updated $\dom$.
    \State \label{line:approx2}Compute the approximation $\Ur$ according to Eq.~\eqref{eq:ct-proposed-method} and Eq.~\eqref{eq:least_squares}.
    \State \label{line:eval2}Compute the pointwise error $\varepsilon$ at the collocation nodes in $\Sr$ as in Eq.~\eqref{eq:pointwise}.
    \EndWhile
    \end{algorithmic}
\end{algorithm}

Note that the tolerance $tol$ in Alg.~\ref{alg:adaptive_interpolation} is kept fixed through the algorithm, although it can be updated adaptively, as discussed in Sec.~\ref{sec:numerical_eaxmples}. 
Moreover, let us suppose that the sequence $\dom$ is always completed by a empty subdomain to guarantee that the update of $\dom$ in Line~ \ref{line:update} is possible.

\section{Numerical experiments}
\label{sec:numerical_eaxmples}
In this section, we test the proposed method on a selection of five 
functions with varying regularity and analyze the method performance for the approximation of different types of singularities.

The software routines developed for the spatially adaptive method proposed in this paper are implemented in MATLAB leveraging the Sparse Grids MATLAB Kit (SGMK) \cite{piazzola2024} and the MATLAB library GeoPDEs \cite{GeoPDEs_1,GeoPDEs_2}, which provides an implementation of hierarchical B-spline constructions.

\subsection{Experimental setup}
\begin{figure}[!t]
    \centering

    \begin{subfigure}[b]{0.30\linewidth}
        \centering
        \includegraphics[width=\linewidth]{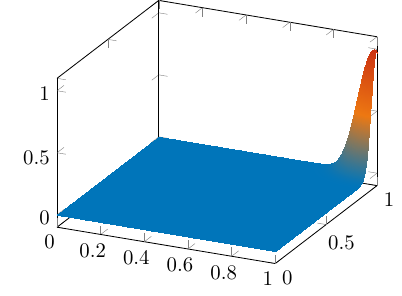}
        \caption{Gaussian peak $\sestotest$}
    \end{subfigure}
    \hfill
    \begin{subfigure}[b]{0.30\linewidth}
        \centering
        \includegraphics[width=\linewidth]{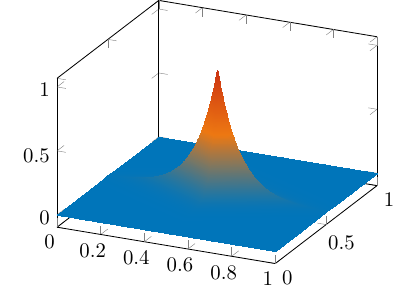}
        \caption{Exponential absolute value $\primotest$}
    \end{subfigure}
    \hfill
    \begin{subfigure}[b]{0.30\linewidth}
        \centering
        \includegraphics[width=\linewidth]{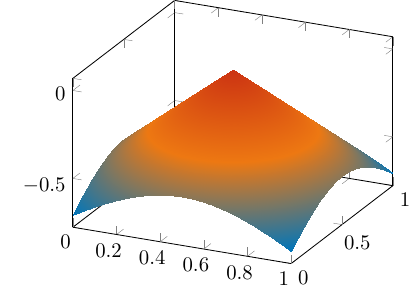}
        \caption{Cone $\decimotest$}
    \end{subfigure}

    \vspace{1em}

    \begin{subfigure}[b]{0.30\linewidth}
        \centering
        \includegraphics[width=\linewidth]{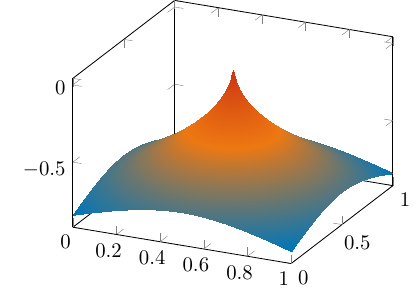}
        \caption{Cusp $\nonotest$}
    \end{subfigure}
    \qquad
    \begin{subfigure}[b]{0.30\linewidth}
        \centering
        \includegraphics[width=\linewidth]{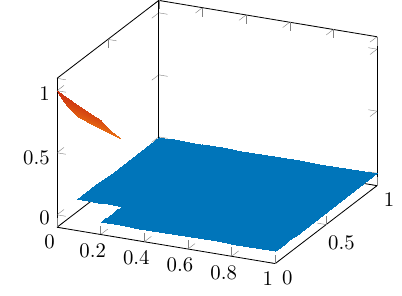}
        \caption{Discontinuous function $\secondotest$}
    \end{subfigure}

    \caption{Test functions of the numerical experiments in Sec.~\ref{sec:numerical_eaxmples}.}
    \label{fig:panel}
\end{figure}

For all the numerical tests, we set the domain as $\Omega = [0,1]^N$. The experiments are performed varying the degree of the spline space (from 1 to 3), and the dimension of the function domain (from $N=2$ to $N=4$).
We consider the following functions:
\begin{equation}
\begin{aligned}
        \sestotest(\xx) & =e^{-\sum_{n=1}^N100n\cdot (x_n-0.99)^2}, &
        \primotest(\xx) & =e^{-\sum_{n=1}^N10n\cdot |x_n-0.5|}, \\
        \decimotest(\xx) & =-\left(\sum_{n=1}^N{(x_n-0.5)^2}\right)^{\frac{1}{2}}, &
        \nonotest(\xx) & =-\left(\sum_{n=1}^N{(x_n-0.5)^2}\right)^{\frac{1}{4}},\\
        \secondotest(\xx) & =\begin{cases}
            e^{ -\sum_{n=1}^N n\cdot x_n} & \text{if } \xx\leq 0.2 \\
            0 & \text{otherwise}.
        \end{cases}
        \label{eq:test_functions}
    \end{aligned}
\end{equation}
We selected one function of class $C^\infty$ ($\sestotest$), three continuous but not differentiable functions, either with singularities along hyperplanes ($\primotest$) or concentrated at a single point ($\decimotest$, $\nonotest$), and one discontinuous function ($\secondotest$); in particular, the functions $\sestotest,\primotest,\secondotest$ are variations of the well-known Genz suite of testing functions 
\cite{barthelmann.novak.ritter:high}. 
Fig.~\ref{fig:panel} illustrates the corresponding graphs for the case $N=2$. 

To assess the quality of our approximation method, we compute its root-mean-squared error (RMSE) and
maximum absolute error (MAX) against the true functions in Eq. \eqref{eq:test_functions} over a 
set of 10.000 points in $\Omega$. To properly capture the effect of local refinement,  
these points should be concentrated around the function singularities, where the local refinement acts.

\begin{figure}[!t]
     \centering
     \begin{subfigure}[t]{0.45\linewidth}
         \centering
    \includegraphics{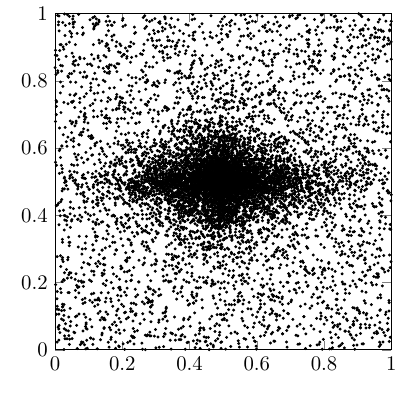}
     \end{subfigure}\hfill\begin{subfigure}[t]{0.45\linewidth}
    \centering
    \includegraphics{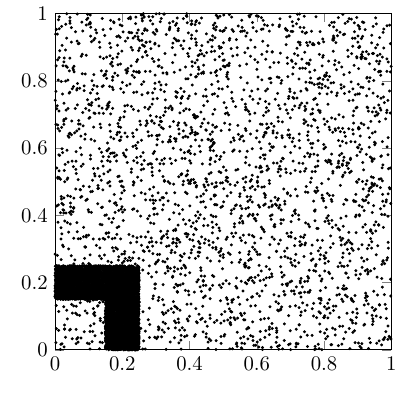}
     \end{subfigure}
     \caption{Evaluation points for the numerical experiments in Sec.~\ref{sec:numerical_eaxmples}.
    MCMC sampling for the test function $\primotest$\  (left) and $\secondotest$\  (right) in the case $N=2$.
     }
     \label{fig:mcmc-tolerance}
\end{figure}

Therefore, rather than a set of equispaced samples, we design an ad-hoc set of points,
obtained with a Markov Chain Monte Carlo sampling algorithm (MCMC - specifically, the slice sampling algorithm \cite{Neal:03} with hyperparamters \emph{thin}=$10$ and \emph{burn-in}=$1000$), 
driven by probability distribution functions (pdf) designed to follow the singularities of the target functions.
In detail, upon denoting by  $\xx_c$ the center of $\Omega$,
$\xx_c = [0.5,0.5\, \ldots]$, 
and by $C$ the circle of radius 0.1 centered in  $\xx_c$ 
the pdfs are defined as follows: 
\begin{align*}
& \rho_{\text{cinf}}(\xx) = \sestotest(\xx)+0.01, \\
& \rho_{\text{czer}}(\xx) = \primotest(\xx)+0.01, \\
& \rho_{\text{cone}}(\xx) = 
\begin{cases}
\decimotest(\xx) + |\min_{\xx \in \Omega} \decimotest(\xx)|+0.01, & \text{for } \xx \in C \\ 
\delta_1+0.01, & \text{otherwise}
\end{cases} \\
& \rho_{\text{cusp}}(\xx) = 
\begin{cases}
\nonotest(\xx) + \left|\min_{\xx \in \Omega} \nonotest(\xx)\right|+0.01, & \text{for } \xx \in C \\
\delta_2+0.01, & \text{otherwise }
\end{cases} \\
& \rho_{\text{disc}}(\xx) = 
\begin{cases}
e^{ -\sum_{n=1}^N n\cdot x_n} + 0.01, & \text{if } 0.15\leq x_n\leq 0.25\ \forall i  \\
0.01, & \text{otherwise}
\end{cases} ,
\end{align*}
where $\delta_1=\frac{{\decimotest}_{|\partial C}+|\min_{\xx \in \Omega} \decimotest(\xx)|}{10}$, 
and $\delta_2=\frac{{\nonotest}_{|\partial C}+|\min_{\xx \in \Omega} \nonotest(\xx)|}{10}$. 
The role of the offsets is to avoid regions with zero pdf, which would contain no samples.
The MCMC samples for the test functions $\primotest$ and $\secondotest$ in the case $N=2$ are shown in Fig.~\ref{fig:mcmc-tolerance}.

For the choice of the tolerance that drives Alg.~\ref{alg:adaptive_interpolation}, we adopted an automatic strategy, inspired by the so-called elbow strategy.
Specifically, at each refinement step, we sort the pointwise errors computed at the collocation nodes,
see Eq.~\eqref{eq:pointwise}, and define the set of (sorted) data $(i, \varepsilon_i)$ 
for $i=1, \ldots, \vert\Sr\vert$. 
We then compute the line $y$, 
interpolating the first and the last error value, so that $y(1) = \varepsilon_1$ and 
$y(\vert\Sr\vert) = \varepsilon_{\vert\Sr\vert}$, 
and compute the point-line distance $\|(i, \varepsilon_i) - y\|_2$ for each data point.
Finally, we choose  $tol = \varepsilon_j$ so that $j = \arg\max_{i}\|(i, \varepsilon_i) - y\|_2$.
The elements containing the nodes whose errors correspond to the data above the tolerance are marked for refinement.

For all the experiments, we set $\tau_0=2$ and $w_0=N+1$, as already mentioned. 
The number of grids, the number of starting collocation nodes, and the multi-index sets are shown in Tab.~\ref{tab:summary}, see also Fig.~\ref{fig:locally_adaptive_grid} for the case $N=2$.
\begin{table}[t]
    \centering
    \begin{tabular}{|c|c|c|c|}
    \hline
        \textbf{$N$} & \textbf{grids} & \textbf{nodes} & \textbf{$\mathcal{I}_{N+1,2}$} \\
        \hline
         2& 3 & 21 & $\left\{[2,2]; [2,3]; [3,2]\right\}$ \\
         \hline
         3 & 4 & 81 & $\left\{[2,2,2];[2,2,3];[2,3,2];[3,2,2]\right\}$\\
         \hline
         4 & 5 & 297 & $\left\{[2,2,2,2];[2,2,2,3];[2,2,3,2];[2,3,2,2];[3,2,2,2]\right\}$\\
         \hline
    \end{tabular}
    \caption{Starting configuration for the experiments of Sec.~\ref{sec:numerical_eaxmples}. The number of grids in the combination technique, the number of collocation nodes, and the multi-index set are reported for  dimension $N=2,3,4$.}
    \label{tab:summary}
\end{table}

\subsection{Baseline methods}

To validate our approach, denoted from now on as \proposed 
(Hierarchical B-splines on Adaptive Sparse Grids),
we compare its results against two alternative baseline methods.

The first method is a variant of \proposed, in which every element of the mesh is marked for refinement 
at each iteration. The result is in practice the approximation scheme in Eq.~\eqref{eq:ct-uniform-method}, see also Fig.~\ref{fig:Sk-grids}: 
a uniform, global refinement of the domain, which implies that tensor-product B-splines will be used instead of hierarchical ones.
Therefore, we refer to this method as \uniform (Tensor-product B-splines on Globally refined Sparse Grids). 
The final approximation of \uniform is still obtained as a linear combination of least-squares approximations on each component grid. The resulting sparse grids are the ones in Fig.~\ref{fig:Sk-grids}. 

\begin{figure}[!t]
\centering
    \begin{subfigure}[b]{0.2\linewidth}
    \centering
    {
    \includegraphics{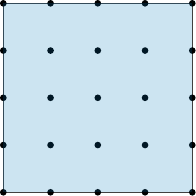}
    }
    \caption{step 0}
    \end{subfigure}\hfill
    \begin{subfigure}[b]{0.2\linewidth}
    \centering
    {
    \includegraphics{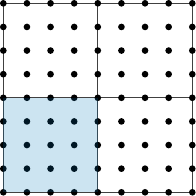}
    }
        \caption{step 1}
    \end{subfigure}\hfill\begin{subfigure}[b]{0.2\linewidth}
    \centering
    {
    \includegraphics{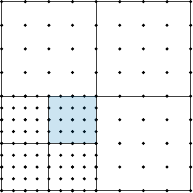}
    }
    \caption{step 2}
    \end{subfigure}\hfill\begin{subfigure}[b]{0.2\linewidth}
    \centering
    {
    \includegraphics{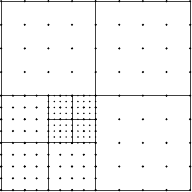}
    }
    \caption{step 3}
    \end{subfigure}
    \caption{
    Refinement steps of grids and index-sets for the \full method.}
    \label{fig:locally_adaptive_gridT}
\end{figure}

\begin{figure}[!t]
\centering

\begin{subfigure}[b]{0.48\textwidth}
    \centering
    \includegraphics{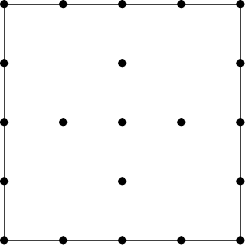}\\
    \caption{}
    \end{subfigure}
    \begin{subfigure}[b]{0.48\textwidth}
    \centering
    \includegraphics{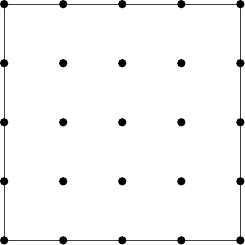}\\
    \caption{}
    \end{subfigure}
    \caption{Starting configuration for the different methods considered in the numerical experiments: \proposed and \uniform, panel (a); \full, panel (b).}
    \label{fig:fullvssparse}
\end{figure}

The second method consists instead in a \emph{single} least-squares approximation,
that is computed at each iteration on a grid with local tensor-product structure,
see Fig.~\ref{fig:locally_adaptive_gridT} for an example (compare this figure against Fig.~\ref{fig:locally_adaptive_grid}) 
and therefore requires using hierarchical B-splines; 
we refer to this method as \full (Hierarchical B-splines on Adaptive local-Tensor Grid).
We construct such approximation by redefining the multi-index sets $\mathcal{I}_{w},\mathcal{I}_{w,\tau}, \mathcal{I}_{w_0,\tau_0,k}$ as follows
\begin{align*}
\mathcal{I}_w        & =\left\{\ii\in \mathbb{N}^N_+ : \| \ii-\boldsymbol{1} \|_\infty\leq w \right\},  \\
\mathcal{I}_{w,\tau} & = \{ \ii \in \mathcal{I}_w, i_n\geq \tau \, \forall n \} \\
\mathcal{I}_{w_0,\tau_0,k} & = \mathcal{I}_{w_0+k,\tau_0+k} ,
\end{align*}
 and setting $\tau_0 = w_0+1$, such that in practice $\mathcal{I}_{w_0,\tau_0,k}$ is a multi-index set with a single multi-index,
$\mathcal{I}_{w_0,\tau_0,k} = \{(w_0+1+k)\boldsymbol{1} \}$. In particular, we set $w_0=2$, such that we start from the
minimal tensor grid  containing all the nodes of the initial $\Sr$ of \proposed, 
see Fig.~\ref{fig:fullvssparse} in the case $N=2$ (cf. also Tab.~\ref{tab:summary}). 
In addition, \proposed and \full independently mark the elements to be refined, hence producing different hierarchical meshes
(\ie \full is \emph{not} obtained a-posteriori by completing the sparse stencil in $\Sr$ to a full tensor-product stencil).
Therefore, the comparison between \proposed and \full is fair and motivated by the aim of using grids that are locally sparse instead of full tensor grids to capture the local features of unknown functions.

\subsection{Discussion}
In this section, we analyze \proposed, \uniform, and \full, for the approximation of the functions in Eq~\eqref{eq:test_functions} in terms of 
the error metrics RMSE and MAX computed on the MCMC evaluation points discussed earlier.
To suitably compare these methods, we define their computational cost (COST) 
as the total number of function evaluations to construct the approximation,
namely the cardinality of their corresponding $\Sr$.

\begin{figure}[!t]
\begin{subfigure}{0.23\linewidth}
\centering
\includegraphics[width=0.8\textwidth]{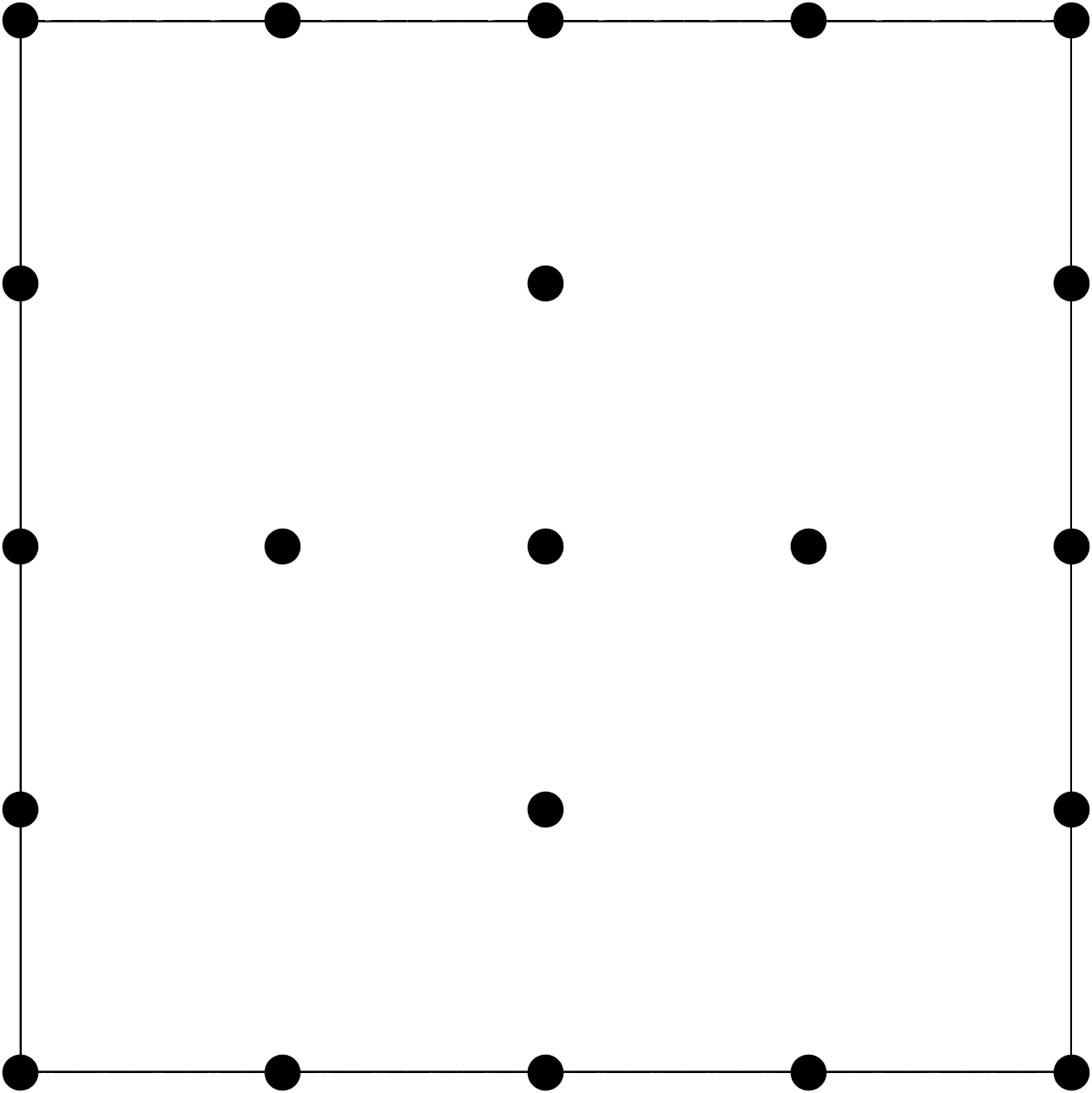}
\end{subfigure}\hfill
\begin{subfigure}{0.23\linewidth}
\centering
\includegraphics[width=0.8\textwidth]{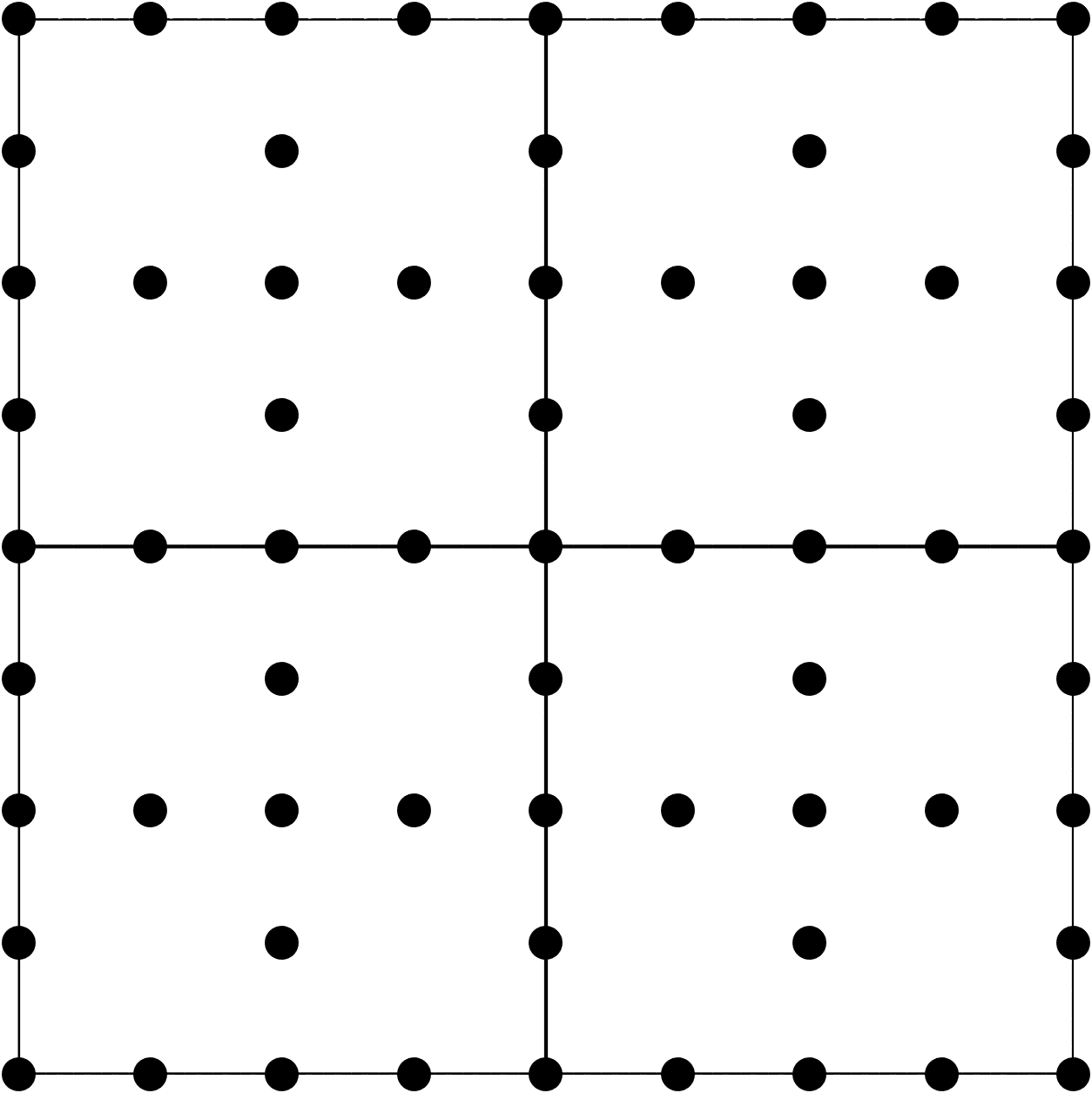}
\end{subfigure}\hfill
\begin{subfigure}{0.23\linewidth}
\centering
\includegraphics[width=0.8\textwidth]{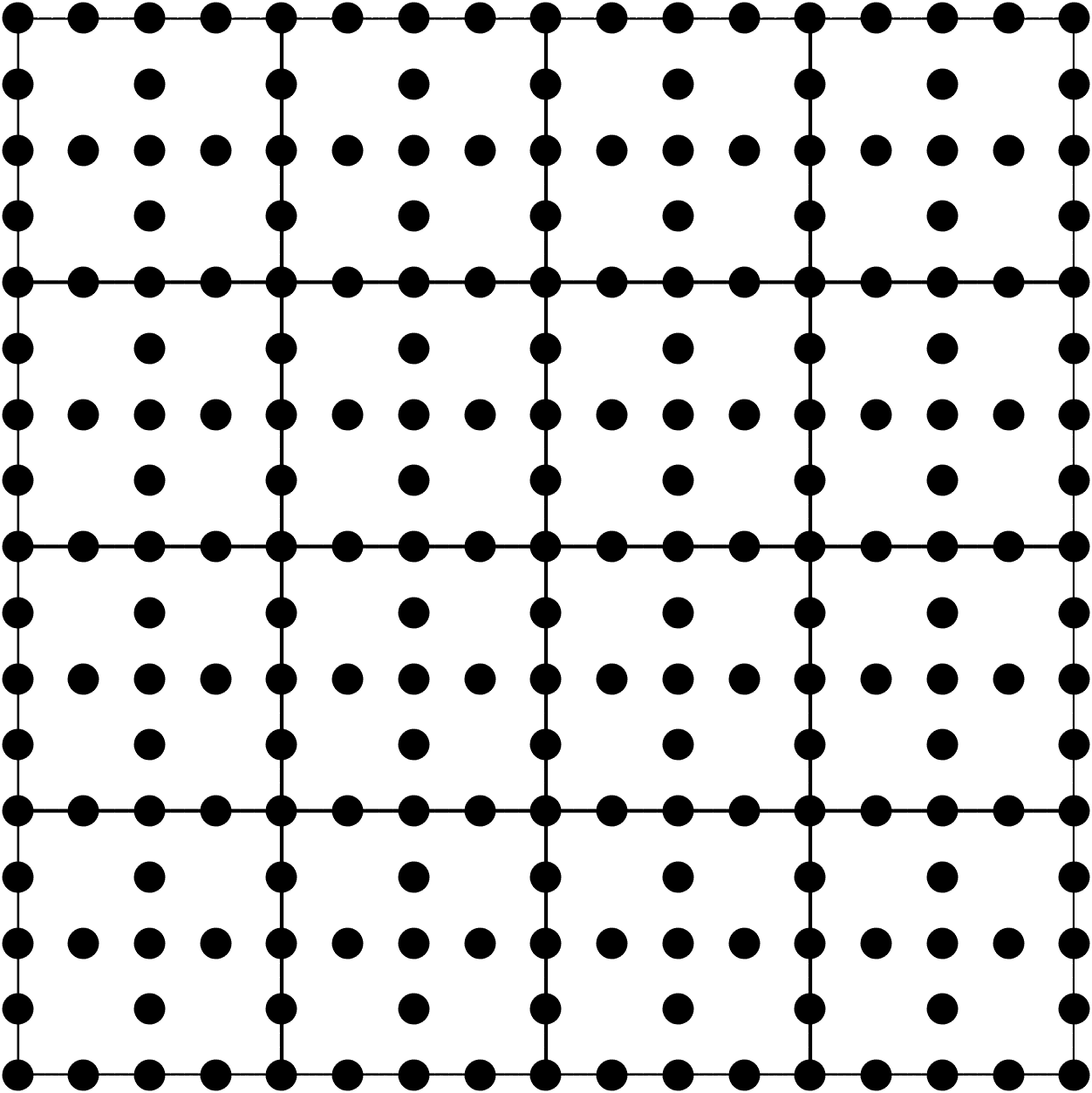}
\end{subfigure}\hfill
\begin{subfigure}{0.23\linewidth}
\centering
\includegraphics[width=0.8\textwidth]{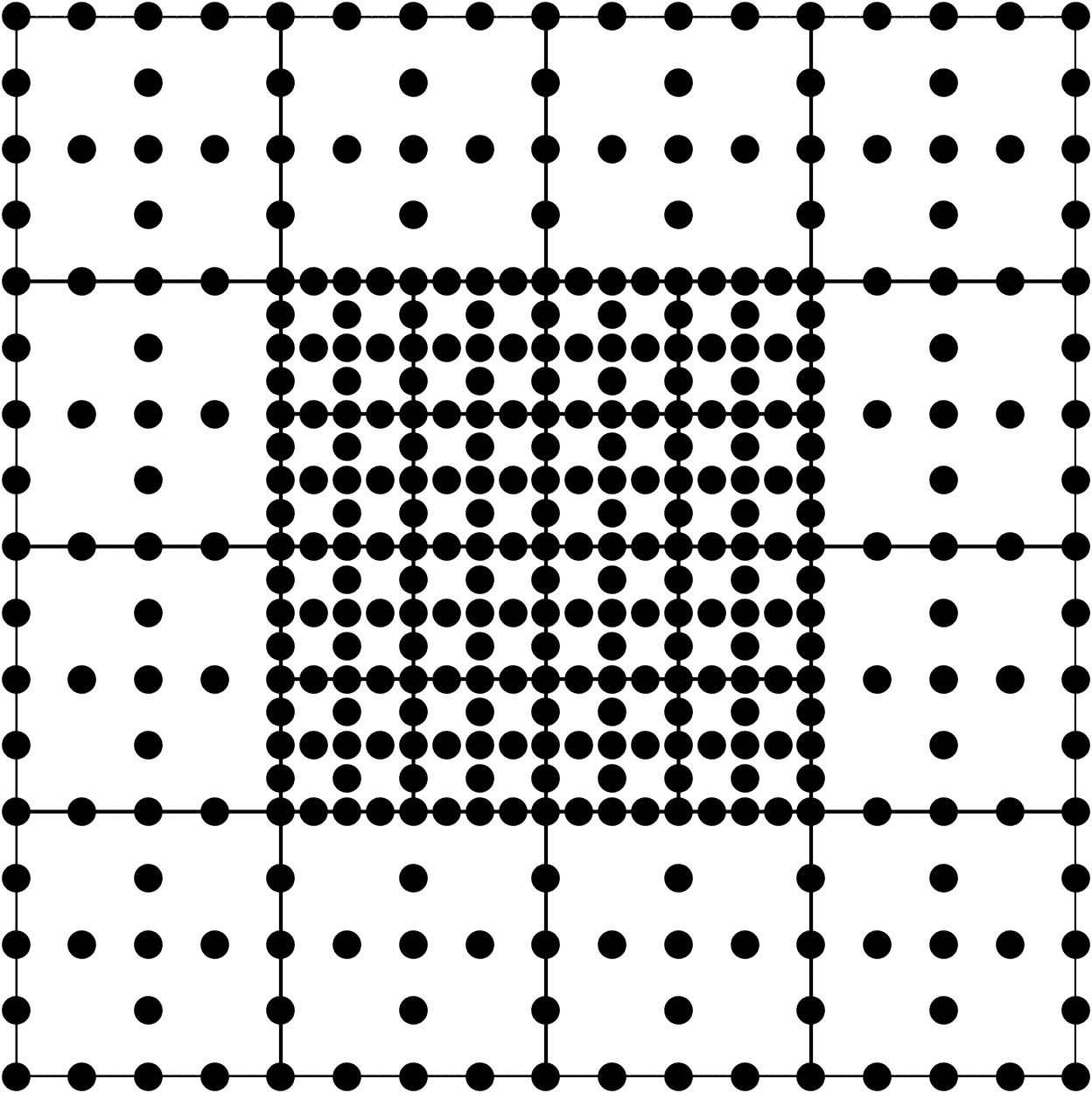}
\end{subfigure}\vspace{20pt}\\
\begin{subfigure}{0.23\linewidth}
\centering
\includegraphics[width=0.8\textwidth]{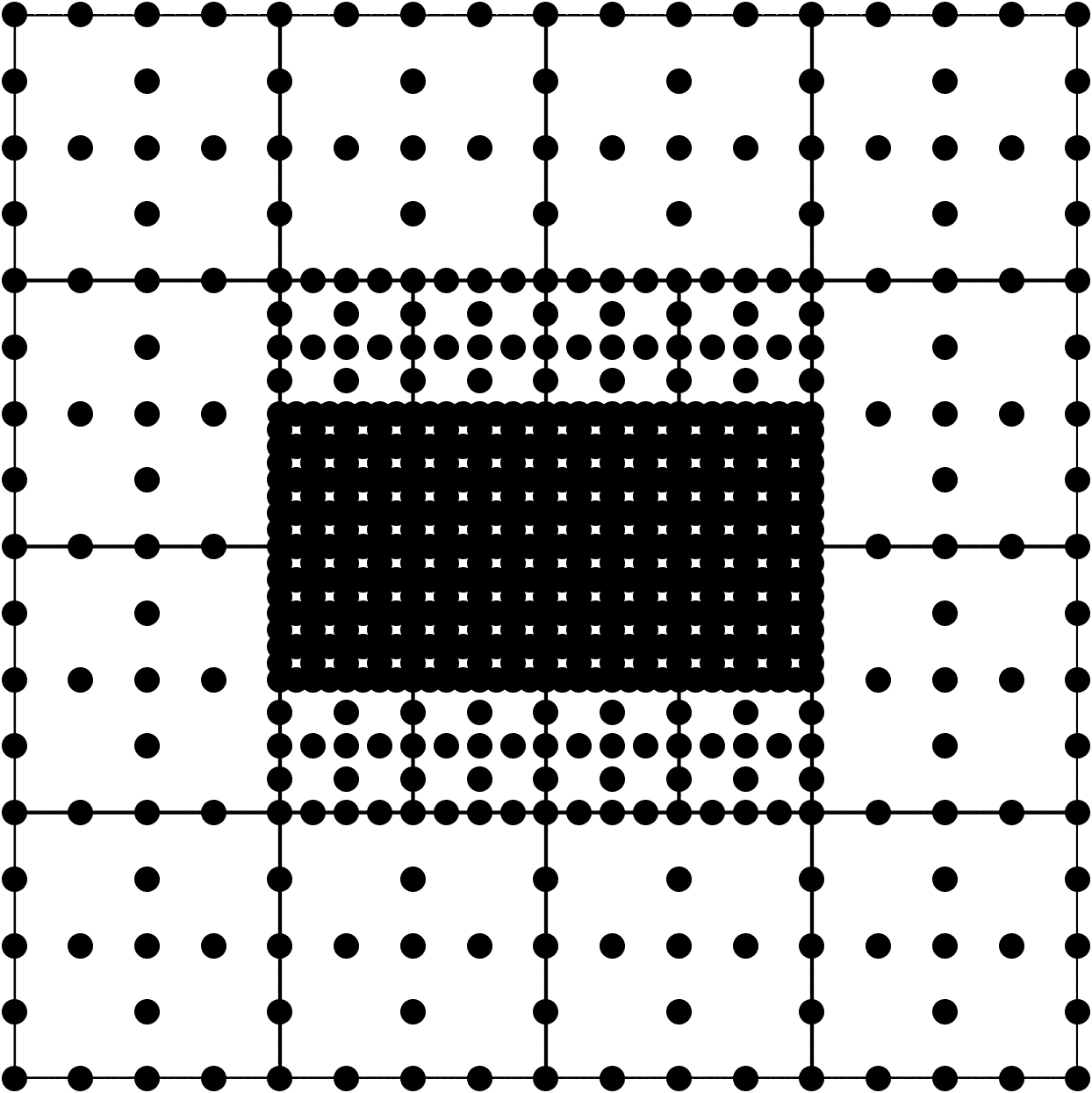}
\end{subfigure}\hfill
\begin{subfigure}{0.23\linewidth}
\centering
\includegraphics[width=0.8\textwidth]{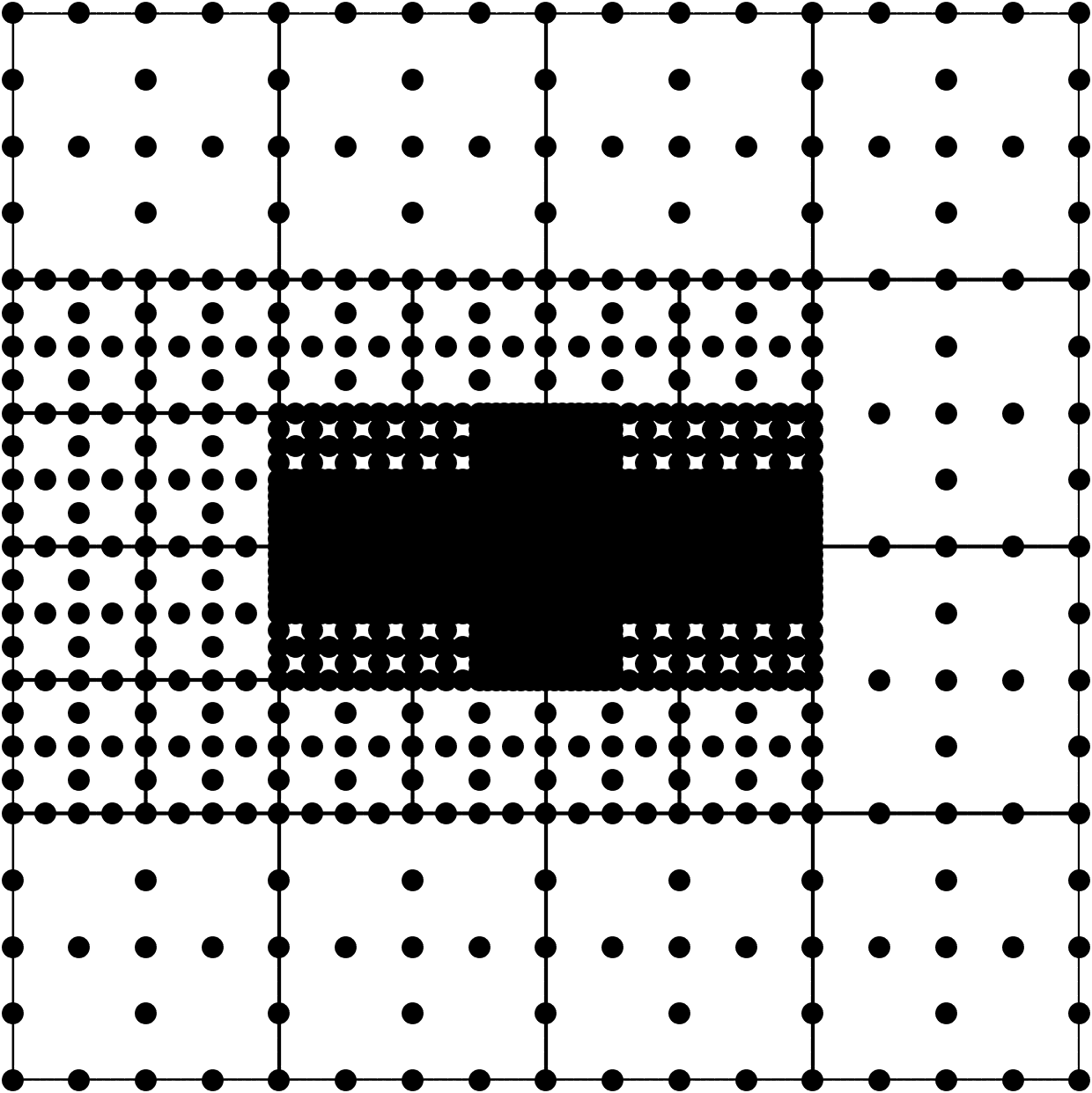}
\end{subfigure}\hfill
\begin{subfigure}{0.23\linewidth}
\centering
\includegraphics[width=0.8\textwidth]{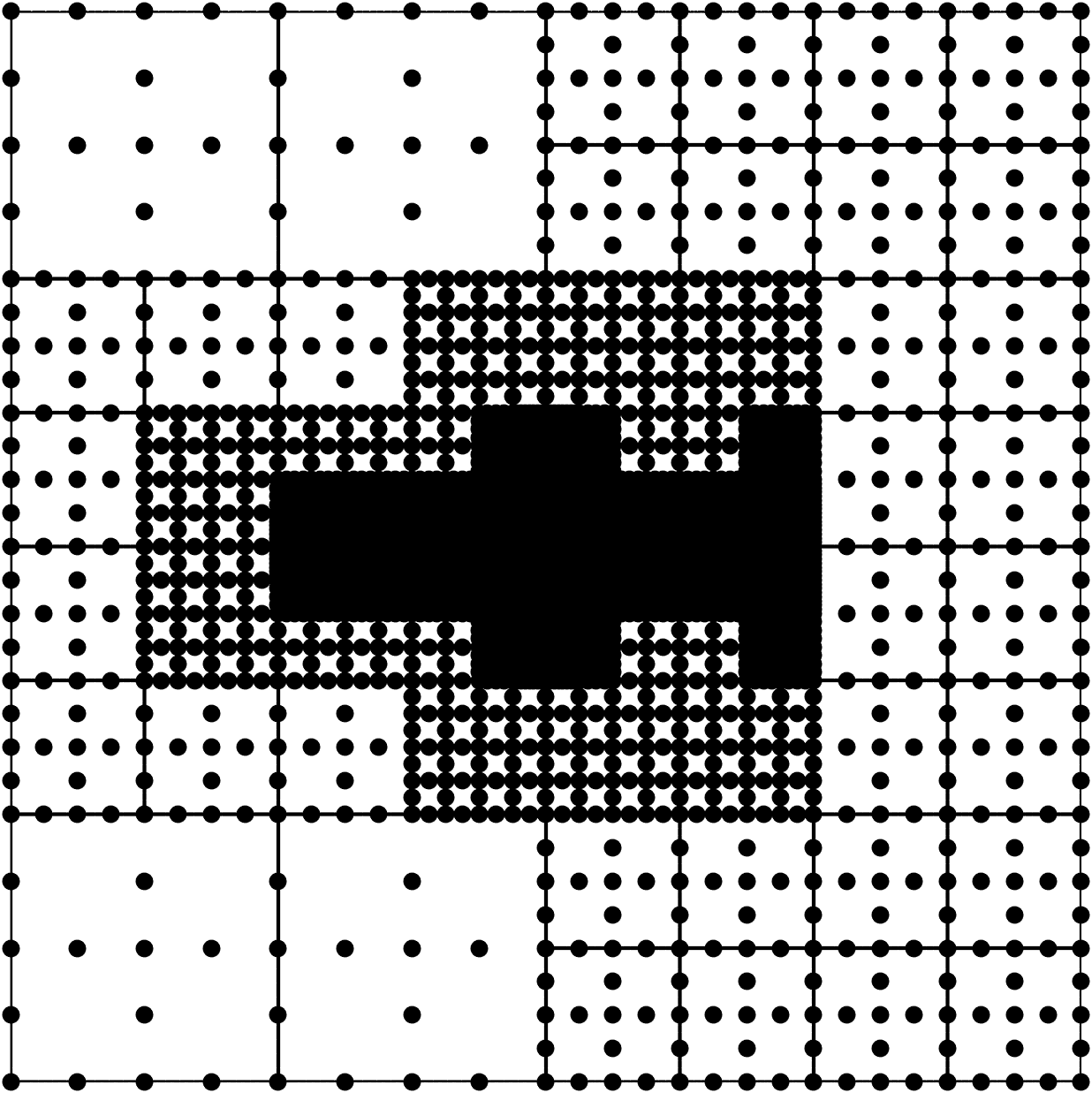}
\end{subfigure}\hfill
\begin{subfigure}{0.23\linewidth}
\centering
\includegraphics[width=0.8\textwidth]{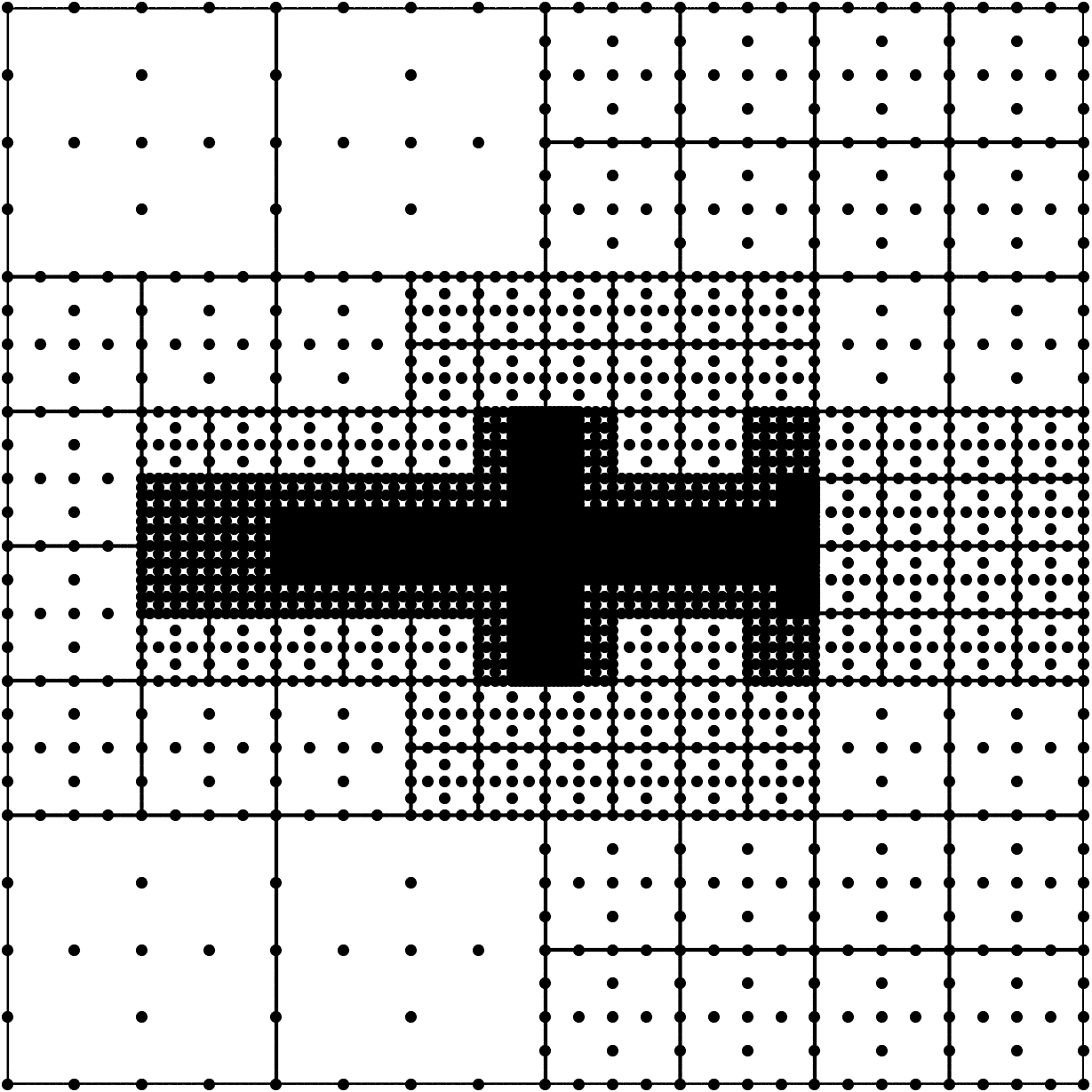}
\end{subfigure}

\caption{Refining steps for test $\primotest$.}
\label{fig:grids_experiments}
\end{figure}

\begin{figure}[!t]
\begin{subfigure}[b]{0.23\textwidth}
\centering
\includegraphics[width=0.8\textwidth]{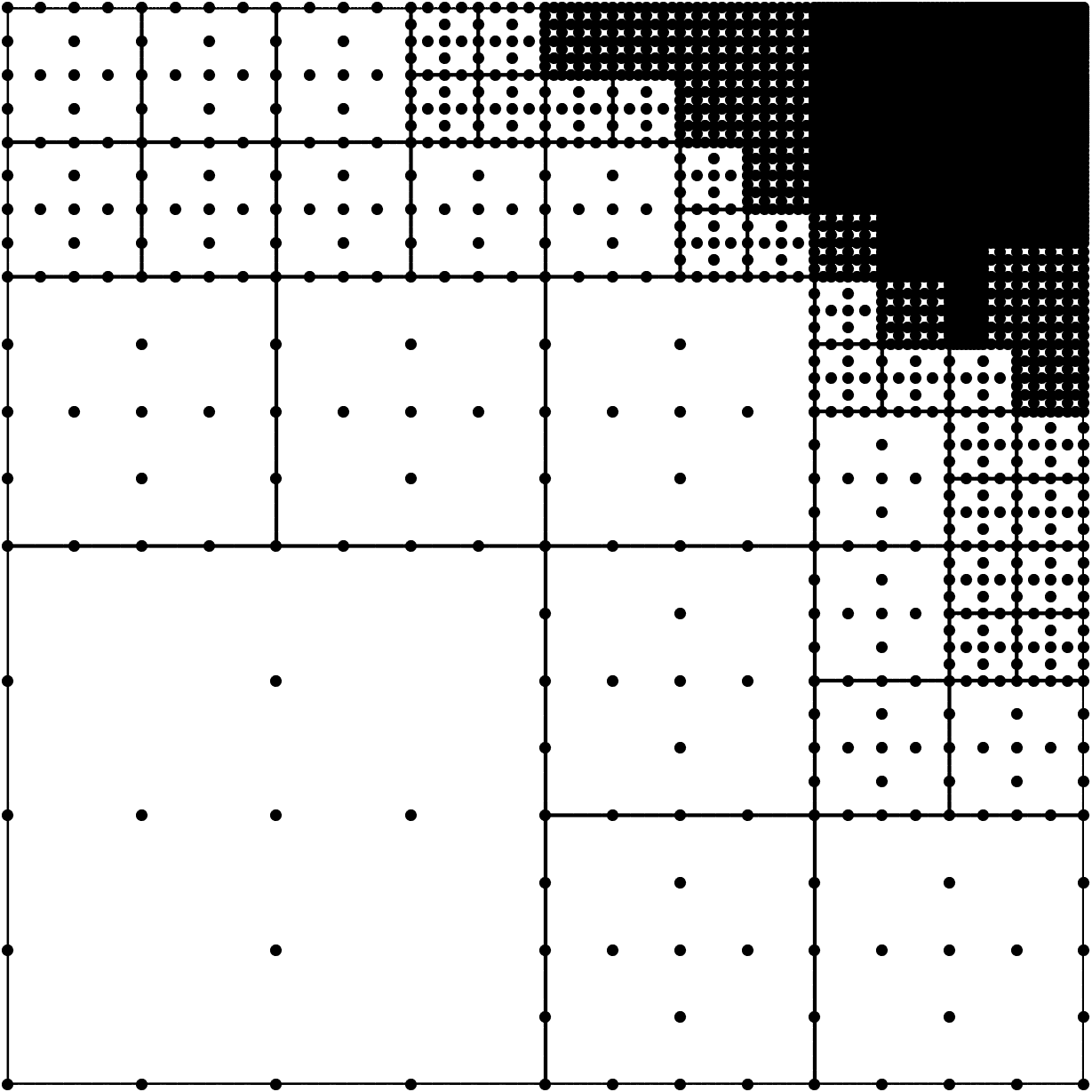}\\
\caption{$\sestotest$}
\end{subfigure}\hfill
\begin{subfigure}[b]{0.23\textwidth}
\centering
\includegraphics[width=0.8\textwidth]{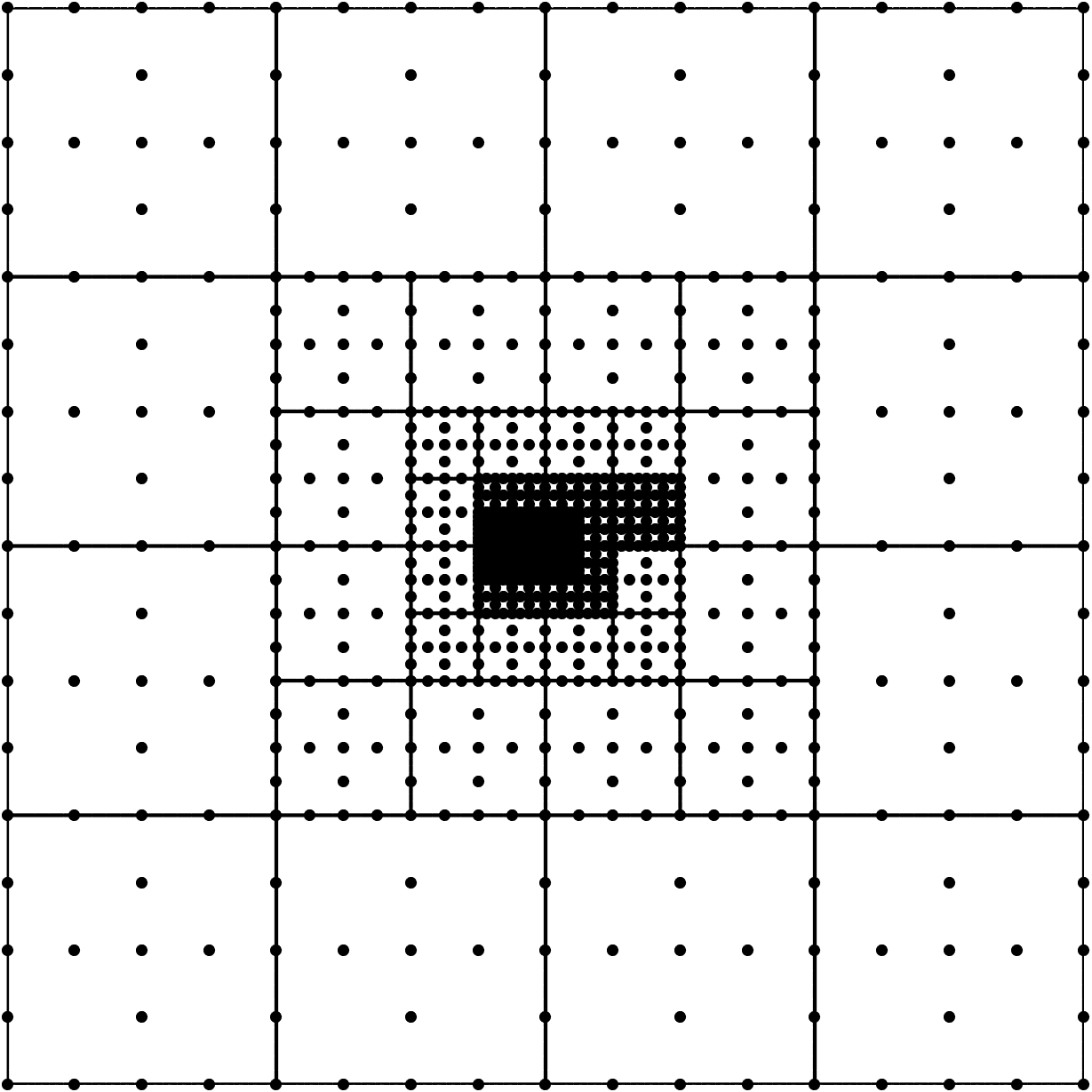}
\caption{$\decimotest$}
\end{subfigure}\hfill
\begin{subfigure}[b]{0.23\textwidth}
\centering
\includegraphics[width=0.8\textwidth]{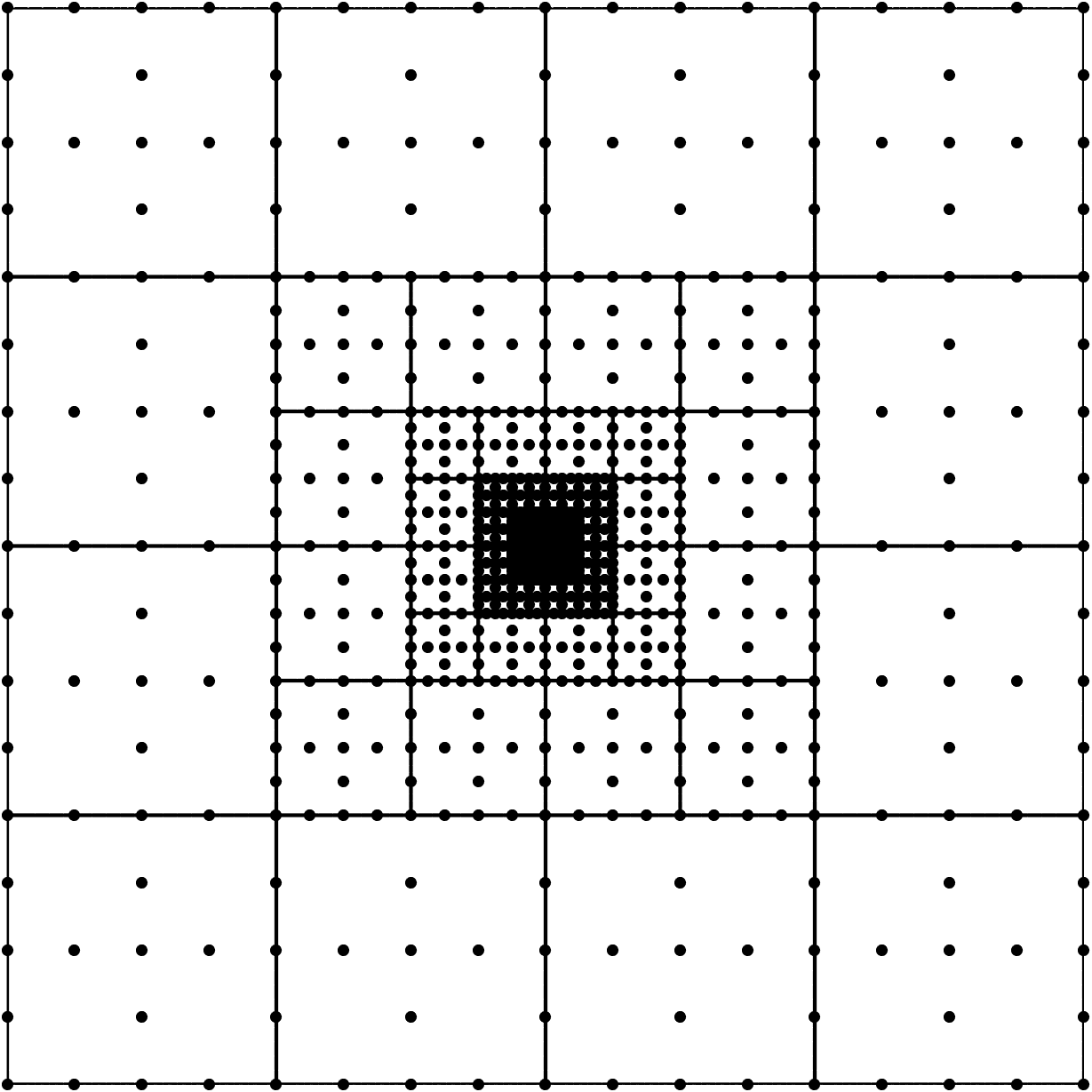}
\caption{$\nonotest$}
\end{subfigure}\hfill 
\begin{subfigure}[b]{0.23\textwidth}
\centering
\includegraphics[width=0.8\textwidth]{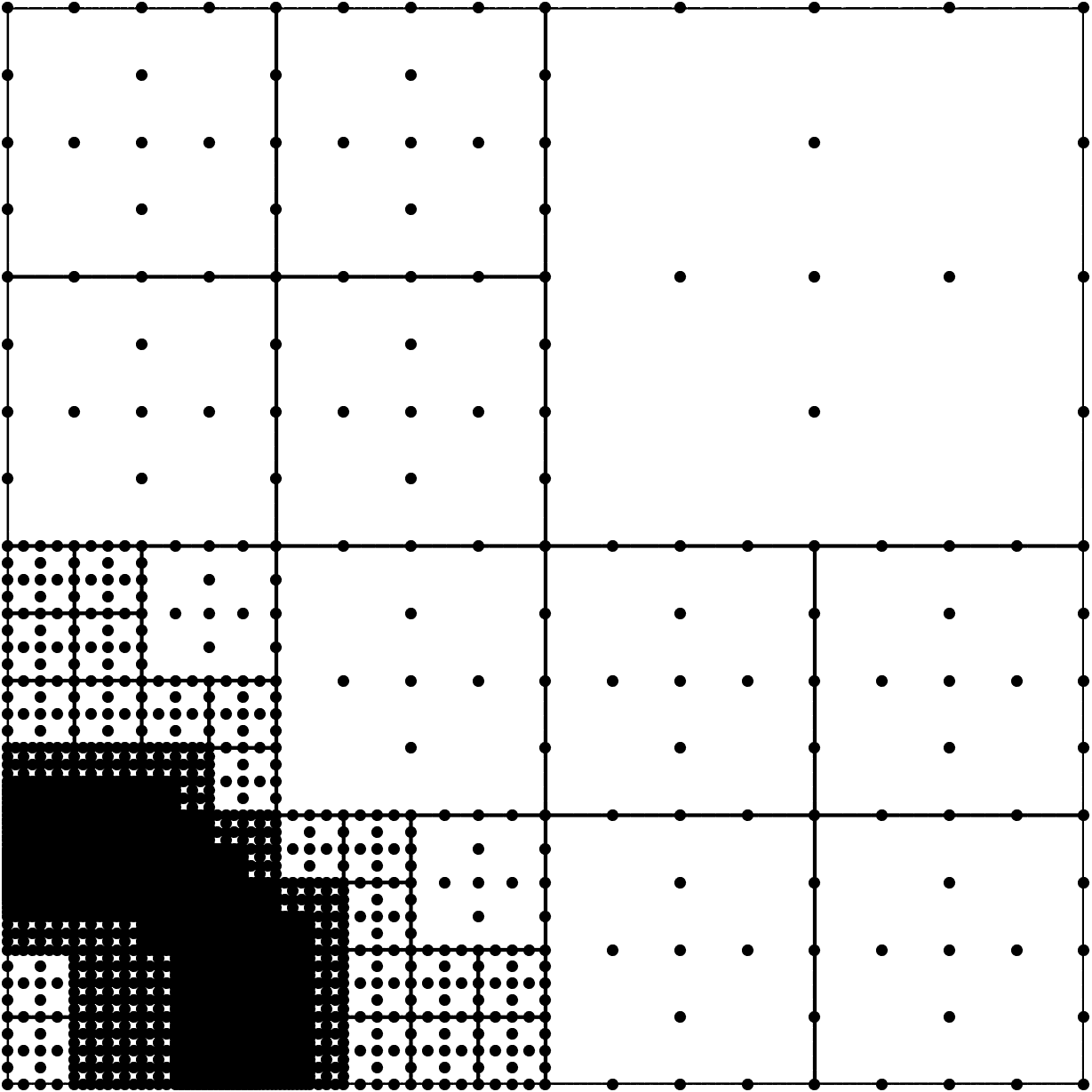}
\caption{$\secondotest$}
\end{subfigure}
    \caption{Mesh and grid for the 8th step in the tests for $N=2$.}
    \label{fig:alltests8}
\end{figure}

For $N=2$, Fig.~\ref{fig:grids_experiments} shows the evolution of the collocation nodes $\Sr$
and of the hierarchical meshes $\HM$
obtained at each iteration of \proposed for the approximation of $\primotest$ with degree $3$,
whereas Fig.~\ref{fig:alltests8} depicts the hierarchical mesh and the collocation nodes at the $8$-th refinement step for the approximation of $\sestotest$, 
$\decimotest$, $\nonotest$, and $\secondotest$ with degree 3. 
Both Figures show that our methodology is quite effective in detecting the areas in which the function
to be approximated features peaks and singularities. 

\begin{figure}[!t]
    \centering
    \includegraphics{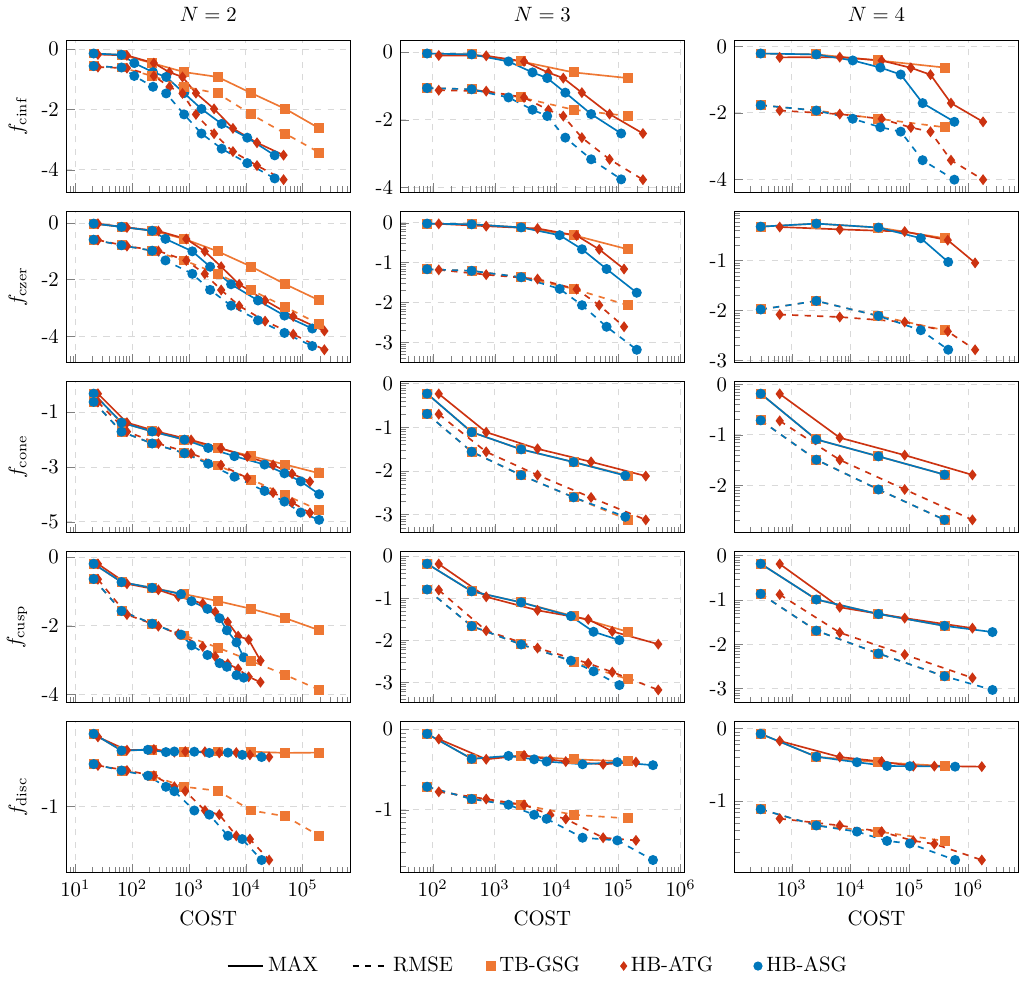}
    \caption{Results of the numerical experiments for splines of degree 1.}
    \label{fig:epk2}
\end{figure}

\begin{figure}[!t]
    \centering
    \includegraphics{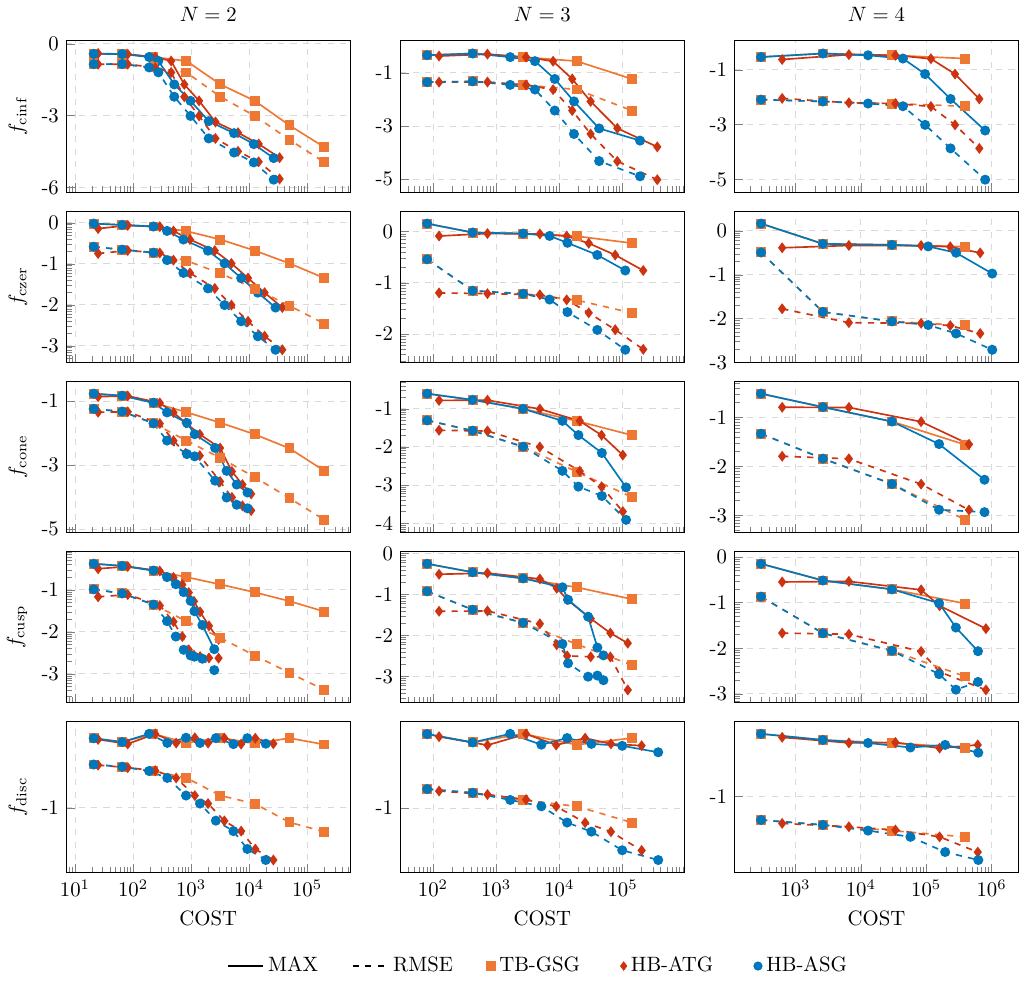}
    \caption{Results of the numerical experiments for splines of degree 2.}
    \label{fig:epk3}
\end{figure}

\begin{figure}[!t]
    \centering
    \includegraphics{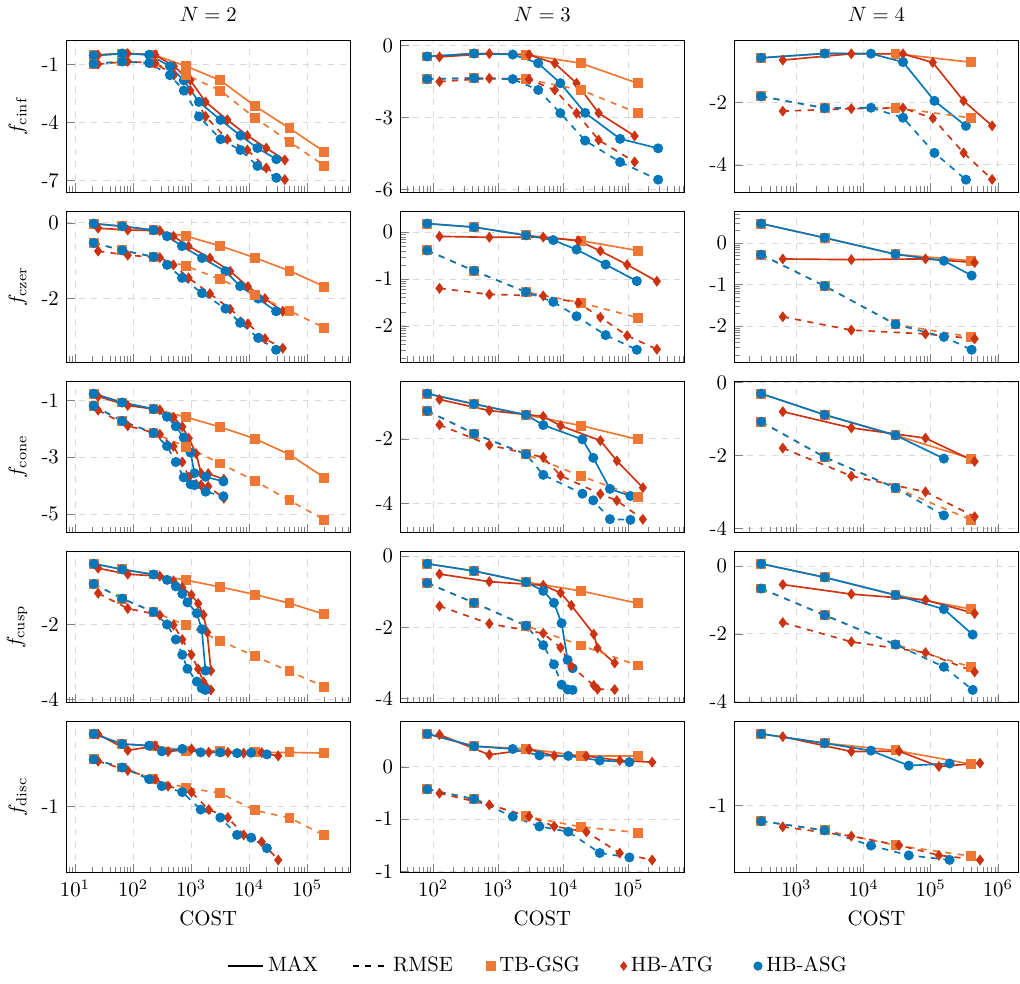}
    \caption{Results of the numerical experiments for splines of degree 3.}
    \label{fig:epk4}
\end{figure}

The trend of RMSE and MAX with respect to COST is shown in Fig.~\ref{fig:epk2} for degree $1$, 
in Fig.~\ref{fig:epk3} for degree $2$, and in Fig.~\ref{fig:epk4} for degree $3$, for $N=2,3,4$. 
The trend of \uniform is a useful baseline for the comparison, since 
uniform refinement lacks the ability to adapt to local features 
and therefore serves as an indicator to understand how many samples are needed before
local refinement actually activates for \proposed (which happens when
the convergence curve of \proposed detaches from that of \uniform). 
For instance, for the approximation of $\nonotest$ in dimension $N=3,4$ 
and $\decimotest$ in dimension $N=4$, the local refinement is not effective since \proposed coincides with \uniform, and \full even shows a worse performance; see
rows 3 and columns 2 and 3, and row 4 and column 3 of Fig.~\ref{fig:epk2}, respectively.
When local refinement becomes effective, \uniform shows the worst performance among the three considered methods, and \proposed always shows a better asymptotic performance with respect to \full. This does not depend on the regularity of the unknown function to be approximated and the polynomial degree, and, as a result, \proposed is the best method among those considered.
The fact that \full is better than \proposed for small COST can be motivated by the fact that, differently from \full, in the first iteration
every component grid of \proposed has too few collocation nodes to ensure a good approximation.
Nonetheless, this gap is rapidly solved after a few refinement steps, making the use of a sparse stencil more efficient than a tensor-grid one.
These results assess that, in the considered cases, a sparse sampling is able to capture the local features of the unknown functions, hence, it is the favorable sampling choice for designing locally refined sparse grids with hierarchical B-splines.

\section{Conclusions}\label{sec:closure} 

We proposed a combination technique of least-squares approximations based on spatially adaptive grids with hierarchical B-splines, building on \cite{obersteiner2021}. This has two key advantages: first, it allows to use hierarchical B-spline constructions, 
that are well-established in the literature for adaptive approximations; second, the combination-technique approach is embarassingly parallelizable,
since the component approximations can be computed in parallel (each of them being furthermore smaller in size than a single locally-tensor-grid approximation). 
The numerical results reported confirm the validity of our approach.

\clearpage

\section*{Acknowledgments}
CB, CG, and LT are members of INdAM-GNCS and were partially supported by the INdAM-GNCS research projects (CUP E53C25002010001). 

CB, CG, SI, LT have been partially supported by ICSC-Centro Nazionale di Ricerca in High Performance
Computing, Big Data, and Quantum Computing, funded by European Union – NextGeneration EU
(CUP B93C22000620006, CUP B83C22002830001).

\bibliographystyle{elsarticle-num-names}
\bibliography{biblio}

\end{document}